\documentclass[11pt]{amsart}
\usepackage{amsmath,amssymb}
\usepackage[hidelinks]{hyperref}
\usepackage[margin=1in]{geometry}
\allowdisplaybreaks[2]
\newtheorem{theorem}{Theorem}[section]
\newtheorem{lemma}[theorem]{Lemma}
\newtheorem{proposition}[theorem]{Proposition}
\newtheorem{corollary}[theorem]{Corollary}
\theoremstyle{definition}
\newtheorem{definition}[theorem]{Definition}
\newcommand{\tightlist}{\setlength{\itemsep}{0pt}\setlength{\parskip}{0pt}}
\newcommand{\NN}{\mathbb N}
\newcommand{\Spec}{\operatorname{Spec}}
\newcommand{\pred}{\operatorname{pred}}
\newcommand{\succc}{\operatorname{succ}}
\newcommand{\Adj}{\operatorname{Adj}}
\newcommand{\cP}{\mathcal P}
\title{A scattered linear order with the Slaman--Wehner spectrum}
\author{Keng Meng Ng}
\begin{document}
\begin{abstract}
We construct a scattered linear order of Hausdorff rank $2$ which has no computable presentation and which has a presentation of every nonzero Turing degree. A single Turing functional computes, from every noncomputable oracle $X$, a presentation of the order of degree exactly $\deg_T(X)$. The diagonalization against a computable linear order uses, for one point of an interval of that order, both the number of its predecessors and the number of its successors in the interval. We also construct a computable scattered linear order of Hausdorff rank $2$ that is not isomorphic to the order of the isolated paths of any computable binary tree without dead ends all of whose paths are computable.
\end{abstract}
\maketitle
\section{Introduction}

In this paper a linear order is a structure in the language whose only symbol is the strict order relation $<$. A \emph{presentation} of a countably infinite linear order $L$ is a linear order with domain $\NN=\{0,1,\ldots\}$ isomorphic to $L$. We regard its order relation as a set of natural numbers by means of a fixed computable pairing function, and the \emph{degree} of the presentation is the Turing degree of this set; since the domain is $\NN$, this is also the degree of its atomic diagram. The \emph{degree spectrum} $\Spec(L)$ is the set of degrees of the presentations of $L$. We write $A\le_T X$ if $A$ is computable from the oracle $X$, $\deg_T(X)$ for the Turing degree of $X$, and $\mathbf 0$ for the degree of the computable sets.

Slaman and Wehner independently constructed countable structures whose degree spectra consist of all nonzero Turing degrees \cite{Slaman,Wehner}. Downey asked~\cite{DowneyPresentations} whether the same spectrum can occur for a linear order; this is Question~1.4 in Hirschfeldt's survey \cite{Hirschfeldt}. Miller constructed a linear order with no computable presentation whose spectrum contains every nonzero $\Delta^0_2$ degree \cite{Miller}; here a set is $\Delta^0_2$ if it is computable in the halting set $0'$, equivalently if its characteristic function is the pointwise limit of a computable sequence of functions. Chisholm and Downey independently showed that the spectrum of Miller's order contains every hyperimmune degree, as reported in \cite[Theorem~4.11]{FrolovEtAl}. (A degree is hyperimmune if it computes a total function that is not eventually dominated by any computable function.)

The restriction to the order language matters. Kalimullin obtained the full spectrum for the rational order with an added equivalence relation \cite[Corollary~2(2)]{Kalimullin} (in that corollary, take both auxiliary degrees to be $\mathbf 0$); the rational order alone has a computable presentation. Crittenden and Harrison-Trainor obtained the spectrum for torsion-free abelian groups and noted that the case of linear orders remained open \cite[\S1]{CrittendenHT}.

A linear order is \emph{scattered} if the order of the rationals does not embed into it. Two points of a linear order are at \emph{finite distance} if the closed interval between them is finite; this is an equivalence relation whose classes, the \emph{blocks}, are convex, and the quotient order is the \emph{finite condensation} \cite{Rosenstein}. The Hausdorff rank of a scattered order is defined in \cite[Definition~1]{AlvirRossegger}. By \cite[Proposition~5]{AlvirRossegger}, the rank of $L$ is the least ordinal $\alpha$ such that $L/{\sim_\alpha}$ is finite, where $\sim_1$ is the relation of finite distance and $\sim_{\beta+1}$ is the relation of finite distance on $L/{\sim_\beta}$, pulled back to $L$ \cite[Definition~2]{AlvirRossegger}. (The general definition also uses $\sim_0$, which is equality, and unions at limit ordinals; only $\sim_1$ and $\sim_2$ are needed here.) So an order whose finite condensation has type $\omega$ has rank $2$. An order of rank at most $1$ is a finite sum of locally finite blocks, each finite or of type $\omega$, $\omega^*$ or $\zeta$. It therefore has a computable presentation. Frolov~\cite{FrolovScattered} constructed a low$_2$ scattered order with no computable presentation, and Zubkov~\cite{Zubkov} a low scattered order of rank $2$, with finite condensation of type $\omega$, with no computable presentation. Zubkov's use of copies of the integers and of finite blocks of odd length to separate markers is close to our use of separators. In our order there are infinitely many ascending and descending cuts, so the theorem of Kach and Montalb\'an~\cite{KachMontalbanCuts} (finitely many descending cuts and a low$_n$ presentation give a computable presentation) does not apply. We show that a single order of this form has presentations in every nonzero degree.

\begin{theorem}\label{thm:main}
There is a countably infinite scattered linear order $L$ whose finite condensation has order type $\omega$, so that $L$ has Hausdorff rank $2$, with
\[
  \Spec(L)=\{\mathbf d:\mathbf d\ne\mathbf 0\}.
\]
Moreover there is a Turing functional $\Phi$ such that $\Phi^X$ is total for every $X\in 2^\omega$ and, for every noncomputable $X$, $\Phi^X$ is a presentation of $L$ of degree $\deg_T(X)$.
\end{theorem}

Theorem~\ref{thm:main} answers Downey's question~\cite{DowneyPresentations} affirmatively and refutes the conjecture in Hirschfeldt's survey~\cite{Hirschfeldt} that no scattered linear order has this spectrum.

A \emph{binary tree} is a set $T$ of finite binary strings closed under initial segments. A \emph{path} of $T$ is an infinite binary sequence all of whose finite initial segments belong to $T$, and $[T]$ is the set of paths. $T$ has \emph{no dead ends} if every string of $T$ has a proper extension in $T$. A path $P$ is \emph{isolated} if some finite initial segment of $P$ is an initial segment of no other path. We write $L(T)$ for the set of isolated paths of $T$ in the lexicographic order, in which two different paths are compared at the first bit where they differ, $0$ before $1$. A \emph{PAC tree} is a computable binary tree with no dead ends each of whose paths is computable \cite[Definition~1.7]{Hirschfeldt}. Questions~1.11 and~1.12 of \cite{Hirschfeldt}, which the survey attributes to Schweber, ask whether there is a PAC tree $T$ for which $L(T)$ has no computable presentation, and whether every computable scattered linear order is isomorphic to $L(T)$ for some PAC tree $T$. We write $K+1$ for the order $K$ followed by one new greatest point.

\begin{theorem}\label{thm:pac}
Let $L$ be the order of Theorem~\ref{thm:main}.
\begin{enumerate}\tightlist
\item[(1)] There is a computable binary tree $T$ without dead ends and with only countably many paths such that $L(T)\cong L$.
\item[(2)] Let $T$ be a computable binary tree without dead ends and with only countably many paths such that $L(T)\cong L$. Then every path of $T$ is computable in $0'$, infinitely many paths of $T$ are not computable, and every noncomputable path of $T$ is the limit, from below and from above in the lexicographic order, of isolated paths of $T$. In particular, $L$ is not isomorphic to $L(T)$ for any PAC tree $T$.
\item[(3)] There is a computable scattered linear order $K$ of Hausdorff rank $2$ such that neither $K$ nor $K+1$ is isomorphic to $L(T)$ for any PAC tree $T$. The tree in~(1) can be taken to be the tree of cuts of $K+1$ (Lemma~\ref{lem:treeofcuts}).
\end{enumerate}
\end{theorem}

Part~(3) answers Question~1.12 of \cite{Hirschfeldt} negatively. Theorem~\ref{thm:pac} does not answer Question~1.11.

\subsection*{The main ideas in brief}

This subsection describes, without technical detail, how the two theorems are proved; Section~\ref{sec:informal} gives a longer informal description of the construction.

\smallskip\noindent\textit{Theorem~\ref{thm:main}: the shape of $L$.} The order is a long sum of pieces $S_0+M_0+S_1+M_1+\cdots$. The pieces $S_e$ are \emph{separators}: they are determined by the order alone in any presentation of $L$, because they contain a finite block of an odd number of points, a different odd number for each $e$, and no other finite block has an odd size. (Lemma~\ref{lem:separators} makes this precise: the finite chains that mark two consecutive separators, and the interval between them, are unique. No effective search for them is claimed, and no point of a copy of $\zeta$ is singled out.) The piece $M_e$ is the \emph{interval} between two consecutive separators, and it is the part that we design to defeat the $e$-th computable presentation attempt. Everything else about $L$ is fixed in advance.

\smallskip\noindent\textit{Step 1: why there is no computable presentation.} Suppose the $e$-th program defines a computable linear order $B_e$ isomorphic to $L$. The separators determine, inside $B_e$, the infinite interval that corresponds to $M_e$ (we never need to find it effectively). Pick one point $y$ of this interval (the construction picks a specific one, with enough points of the interval on both sides of it; see Subsection~\ref{subsec:computable}). It has some number $a$ of points below it and some number $b$ of points above it in the interval, and at least one of $a,b$ is infinite. We build $M_e$ as a chain of $h(a)$ points followed by a chain of $h(b)$ points, where $h(n)$ is $n$ rounded down to an even number and $h(\infty)=\infty$ (an infinite chain going up if $a$ is infinite, and an infinite chain going down if $b$ is infinite). Then no point of $M_e$ has exactly $a$ points below and $b$ points above, so $y$ has no image under an isomorphism, a contradiction. This argument needs both numbers: with only the number of predecessors, the order $\omega+\omega^*$ contains points with infinitely many predecessors, so this argument could not exclude it (this says nothing about other strategies).

\smallskip\noindent\textit{Step 2: we do not know $a$ and $b$.} We cannot recognize the interval, and we only learn about $a$ and $b$ in the limit. We therefore guess. A \emph{candidate} is a finite list of points that might be the markers around the interval. The statement that a candidate is correct is a $\Pi^0_2$ statement, so a computable schedule can visit exactly the correct candidates infinitely often. Smaller candidates have priority, and whenever a candidate is visited, all lower-priority candidates are reset. The candidate that matters is the least one visited infinitely often. After its last reset it sees approximations to $a$ and $b$ that never decrease and converge (at least one of them grows without bound), and it builds $M_e$ so that the number of points it has put on the left never exceeds the current approximation to $h(a)$, and likewise on the right.

\smallskip\noindent\textit{Step 3: building the interval, and where the oracle enters.} The interval grows by four new points at every stage. Some points are \emph{committed} to the left part and form an initial segment, some are committed to the right part and form a final segment, and the rest lie in between. If we simply added a point to each end and committed it when the bound allowed, other candidates could put points into the middle that would never be committed, and the result would not be a chain of $h(a)$ points followed by a chain of $h(b)$ points. So we work with a \emph{pivot}. When there is none, we add two of the four new points at the two ends of the uncommitted part (committing each when its bound allows) and then, if an uncommitted point remains, pick as pivot the uncommitted point $z$ with the least numerical label. If none remains (both new points were committed and nothing else was uncommitted), the other two new points go into the empty middle and there is no pivot until the next visit. When $z$ is chosen we remember how many points lie on each side of it, and during that round, until $z$ is committed or the candidate is reset, put all new points on one side of $z$, chosen by a bit of the oracle $X$. The count on the other side stays frozen. At the first later visit at which the approximation on the frozen side strictly exceeds its frozen count, there is room to commit $z$ and everything beyond it, and we do so. If instead only the approximation on the growing side exceeds its saved count, this comparison does not show that there is room for $z$ on that side, since the count there has grown since it was saved; so we do not commit $z$, but take a new snapshot of the counts and let the next bit of $X$ choose the side. This continues round after round.

\smallskip\noindent\textit{Step 4: why this works when $X$ is noncomputable.} Consider the least candidate visited infinitely often, after its last reset, and suppose that a pivot $z$ chosen in this run is never committed. Then the end of each round is the first later visit of this candidate at which one approximation strictly exceeds its saved count, and only the side that received the new points can do this. So the schedule and the approximations, which are computable, tell us the next bit of $X$ at the end of each round. Moreover, since exactly four points are added per stage, the new saved counts are determined by the stages at which the rounds start and end (the first round of $z$ is two points shorter, since two points of its starting stage arrive before $z$ is chosen). Starting from finitely many numbers (besides $e$ and the candidate, the stage at which $z$ was chosen and its two saved counts), we therefore compute all of $X$. If $X$ is noncomputable, this is impossible, so every point is eventually committed and the interval has exactly the intended order type. (If no candidate is visited infinitely often, the interval is $\omega+\omega^*$ for every $X$.) For a computable $X$ the construction can leave $z$ uncommitted forever. This happens for the alternating sequence used in Section~\ref{sec:K}, in infinitely many intervals: otherwise changing finitely many intervals would give a computable presentation of $L$ (see the remark after Lemma~\ref{lem:alternating}). The degree $\mathbf 0$ is excluded for the different reason given in Step~1.

\smallskip\noindent\textit{Step 5: presentations of every nonzero degree.} For every oracle $X$, the construction produces a linear order computable in $X$, which is a presentation of $L$ when $X$ is noncomputable. To make it compute $X$ as well, we exchange the labels $2n$ and $2n+1$ exactly when their order in this raw order disagrees with the bit $X(n)$, so that $2n$ precedes $2n+1$ if and only if $X(n)=1$; this changes the presentation but not the isomorphism type. So every noncomputable $X$ gives a presentation of degree exactly $\deg_T(X)$.

\smallskip\noindent\textit{Theorem~\ref{thm:pac}: trees, cuts and adjacent pairs.} A nonempty computable binary tree without dead ends has an associated computable linear order, of its splitting nodes together with two new endpoints, whose \emph{cuts} (initial segments containing the least point but not the greatest) correspond to the paths of the tree, with the same Turing degrees. The isolated paths correspond to the cuts at adjacent pairs, so the order $L(T)$ of isolated paths is the order of adjacent pairs of that order. Passing to adjacent pairs shrinks every finite block by one point. Going back to a scattered order with endpoints, each finite block grows by one point, and, for the block layouts used in this paper, single points can appear only at boundaries of the following kinds: between the two parts of an interval whose two sides are both infinite (where a single point is allowed but not forced; there can be infinitely many such places), and at the end (where one is forced if the blocks have no last one). This gives part~(1): a suitable computable order, with these single points added, has a tree of cuts whose order of isolated paths is $L$.

For part~(2) suppose such a tree $T$ exists. The nonisolated paths correspond to the cuts at the boundaries between blocks. In an interval with both sides infinite, the boundary between the left part ($\omega$) and the right part ($\omega^*$) is a cut that is computable only if we can compute an increasing sequence in the left part, that is, only if the presentation ``proves'' that the left side is infinite. Such proofs form a $\Sigma^0_3$ relation, which is sound: it never claims that a finite side is infinite. A diagonalization against all sound $\Sigma^0_3$ relations of this kind (using the same guessing of candidates as in Theorem~\ref{thm:main}) shows that each of them misses infinitely many $e$ for which both sides are infinite. For the relation given by the presentation, the corresponding cuts are not computable, so $T$ has noncomputable paths.

For part~(3), the order $K$ is obtained by running the construction with the computable sequence $0,1,0,1,\ldots$ in place of $X$. Its intervals are then computable (possibly with one extra middle point), and assembled with separators whose central chains and outer caps are one point longer than in $L$ they give a computable order $K$. If $K$ or $K+1$ were the order of isolated paths of a PAC tree, going back from adjacent pairs would give a computable order of the same kind, one level up, all of whose cuts are computable, and the argument of part~(2) shows that such an order has a noncomputable cut.

\smallskip\noindent\textit{Outline.} Section~\ref{sec:requirements} fixes notation, defines the order $L$ up to the choice of one interval for each $e$, and states the requirements. Section~\ref{sec:informal} describes the constructions informally. Section~\ref{sec:construction} gives the construction for Theorem~\ref{thm:main}, and Section~\ref{sec:verification} verifies it. Sections~\ref{sec:cuts}--\ref{sec:K} prove Theorem~\ref{thm:pac}.

\section{Requirements and notation}\label{sec:requirements}

\subsection{Notation}\label{subsec:notation}

We identify a set with its characteristic function in $2^\omega$. Let $\bar\omega=\omega\cup\{\infty\}$, with $\infty$ greater than every natural number. We write $\omega$ for the order type of $(\NN,<)$, $\omega^*$ for its reverse, $\zeta$ for the order type of the integers and $\eta$ for that of the rationals; a natural number $n$ used as an order type is the chain with $n$ elements. $A+B$ is the order sum, with $A$ placed before $B$; $\sum_{e\in\omega}A_e$ is the sum in increasing order of $e$, and $\sum_{e\in\omega^*}A_e$ the sum in decreasing order of $e$.

Let $K$ be a linear order. Two points $x<y$ of $K$ are \emph{adjacent} if no point lies strictly between them; then $y$ is the \emph{immediate successor} of $x$ and $x$ the \emph{immediate predecessor} of $y$. We write $F(x)$ if $x$ has no immediate predecessor and $G(x)$ if $x$ has no immediate successor. A chain $x_1<\cdots<x_n$ is \emph{consecutive} if $x_m$ and $x_{m+1}$ are adjacent for every $m$ with $1\le m<n$. If $x_1<\cdots<x_n$ is consecutive, $F(x_1)$ and $G(x_n)$, then $\{x_1,\ldots,x_n\}$ is a block: if $y<x_1$ were at finite distance from $x_1$, the greatest point of the finite set $[y,x_1)$ would be an immediate predecessor of $x_1$, and symmetrically above $x_n$. For $x\in K$ put
\[
 \pred_K(x)=|\{w\in K:w<x\}|,\qquad \succc_K(x)=|\{w\in K:w>x\}|,
\]
both in $\bar\omega$. When $I$ is an interval of a larger order, $\pred_I$ and $\succc_I$ count points of $I$ only.

Let $h(n)=2\lfloor n/2\rfloor$ for $n\in\omega$ and $h(\infty)=\infty$; $h$ is nondecreasing and $h(n)\le n$. For $a,b\in\bar\omega$ let
\[
\begin{gathered}
 U(a)=\begin{cases}a&a<\infty,\\ \omega&a=\infty,\end{cases}
 \qquad
 V(b)=\begin{cases}b&b<\infty,\\ \omega^*&b=\infty,\end{cases}
 \\[2pt] M(a,b)=U(h(a))+V(h(b)).
\end{gathered}
\]

Fix an acceptable numbering $(\varphi_e)$ of the partial computable functions and a computable pairing function $\langle\cdot,\cdot\rangle$, that is, a computable bijection of $\NN^2$ onto $\NN$ (its inverse is then computable). For each $e$ let $B_e$ be the partial binary relation on $\NN$ with $x<_e y$ if $\varphi_e(\langle x,y\rangle)=1$ and $x\not<_e y$ if $\varphi_e(\langle x,y\rangle)=0$; $B_e$ is \emph{total} if $\varphi_e(\langle x,y\rangle)\in\{0,1\}$ for all $x,y$. Every computable presentation of a countably infinite linear order is a total $B_e$. ``Computable'' means computable without an oracle. A relation $Q(\vec m)$ is \emph{uniformly} $\Pi^0_2$ if $Q(\vec m)\iff\forall n\,\exists t\,R(\vec m,n,t)$ for one computable $R$; $\Sigma^0_3$ and $\Pi^0_3$ are defined as usual. We write $0'$ for the halting set.

The construction uses a few local terms (list, gap, margin, committed point, round). Each is defined once where it is first used; there are no standard names for these objects.

\subsection{The order}

For $e\in\omega$ let
\[
 k_e=2e+3,\qquad S_e=2+\zeta+k_e+\zeta+2 .
\]
The finite chain of length $k_e$ is the \emph{central chain} of $S_e$; $S_e$ has two points before its first copy of $\zeta$ and two points after its second one.

\begin{lemma}\label{lem:rank}
For $a,b\in\bar\omega$, no point $x$ of $M(a,b)$ has $\pred(x)=a$ and $\succc(x)=b$ in $M(a,b)$.
\end{lemma}
\begin{proof}
If $x\in U(h(a))$ then $\pred(x)<a$: if $a<\infty$, $x$ has at most $h(a)-1<a$ predecessors, and if $a=\infty$, every point of $\omega$ has finitely many predecessors. If $x\in V(h(b))$ then $\succc(x)<b$, for the same reasons.
\end{proof}

The order of Theorem~\ref{thm:main} is
\[
 L=\sum_{e\in\omega}(S_e+M_e),
\]
where $M_e=M(a_e,b_e)$ for a pair $(a_e,b_e)\in\bar\omega^2$ with $a_e=\infty$ or $b_e=\infty$, determined in Subsection~\ref{subsec:computable}. The orders $S_e$ mark the boundaries of the intervals $M_e$; they are not named in the language. For the calculation of blocks we regroup $L$ as
\begin{equation}\label{eq:blocks}
 L=2+\sum_{e\in\omega}\bigl(\zeta+k_e+\zeta+D_e+E_e\bigr),\qquad D_e=2+U(h(a_e)),\quad E_e=V(h(b_e))+2,
\end{equation}
where the leading $2$ consists of the first two points of $S_0$, $D_e$ consists of the last two points of $S_e$ followed by $U(h(a_e))$, and $E_e$ consists of $V(h(b_e))$ followed by the first two points of $S_{e+1}$.

\begin{lemma}\label{lem:blocks}
For every choice of the pairs $(a_e,b_e)$ with $a_e=\infty$ or $b_e=\infty$, the blocks of $L$ are exactly the summands displayed in~\eqref{eq:blocks}. Consequently the finite condensation of $L$ has order type $\omega$, $L$ is scattered of Hausdorff rank $2$, and the only finite blocks with an odd number of points are the central chains, of sizes $k_e$.
\end{lemma}
\begin{proof}
Within each summand every closed interval is finite, since each summand is a finite chain or of type $\zeta$, $2+\omega$ or $\omega^*+2$. At each division between consecutive summands, the summand on the left has no last point or the summand on the right has no first point: a copy of $\zeta$ has neither; and at the division between $D_e$ and $E_e$, $D_e$ has no last point if $a_e=\infty$, and $E_e$ has no first point if $b_e=\infty$. Hence no adjacent pair crosses a division. If $x<y$ lay in different summands with $[x,y]$ finite, two consecutive elements of the finite chain $[x,y]$ would form an adjacent pair crossing a division. So the blocks are the summands.

The summands occur in order type $1+\sum_{e\in\omega}5=\omega$. Two distinct points of a copy of $\eta$ in $L$ would lie in different blocks, because infinitely many points of the copy lie between them; so the copy would embed into the finite condensation $\omega$, which is impossible. Hence $L$ is scattered. Its finite condensation $\omega$ is infinite and consists of a single block, so $L$ has rank $2$ by \cite[Proposition~5]{AlvirRossegger}. The finite blocks are the leading $2$, the central chains $k_e$, the $D_e$ with $a_e<\infty$, of size $2+h(a_e)$, and the $E_e$ with $b_e<\infty$, of size $h(b_e)+2$; all except the central chains have an even number of points.
\end{proof}

\subsection{\texorpdfstring{Tuples marking the interval $M_e$}{Tuples marking the interval}}

\begin{definition}\label{def:tuple}
Let $K$ be a linear order and $e\in\omega$. An \emph{$e$-tuple} in $K$ is a sequence
\[
 i=(x_1,\ldots,x_{k_e},\,d_1,d_2,\,f_1,f_2,\,x'_1,\ldots,x'_{k_{e+1}})
\]
of points of $K$ such that
\begin{enumerate}\tightlist
\item[(i)] $x_1<\cdots<x_{k_e}<d_1<d_2<f_1<f_2<x'_1<\cdots<x'_{k_{e+1}}$;
\item[(ii)] the chains $x_1<\cdots<x_{k_e}$ and $x'_1<\cdots<x'_{k_{e+1}}$ are consecutive, and $d_1,d_2$ are adjacent, and $f_1,f_2$ are adjacent;
\item[(iii)] $F(x_1)$, $F(x'_1)$ and $F(d_1)$ hold, and $G(x_{k_e})$, $G(x'_{k_{e+1}})$ and $G(f_2)$ hold;
\item[(iv)] the open interval $(d_2,f_1)$ of $K$ is infinite.
\end{enumerate}
We write $I(i)$ for the open interval $(d_2,f_1)$ of $K$.
\end{definition}

The next lemma is a statement of uniqueness only: it gives no procedure that finds the $e$-tuple in a presentation, and it singles out no point of a copy of $\zeta$.

\begin{lemma}\label{lem:separators}
For each $e$, $L$ has exactly one $e$-tuple: the central chain of $S_e$, the last two points of $S_e$, the first two points of $S_{e+1}$ and the central chain of $S_{e+1}$, in increasing order. Its interval is $M_e$. Consequently every isomorphism of $L$ onto a linear order $K'$ maps $M_e$ onto $I(i')$ for the unique $e$-tuple $i'$ of $K'$.
\end{lemma}
\begin{proof}
Let $i$ be an $e$-tuple in $L$. By (ii), (iii) and the remark in Subsection~\ref{subsec:notation}, $\{x_1,\ldots,x_{k_e}\}$ is a block with $k_e$ points. By Lemma~\ref{lem:blocks} the only block with $k_e$ points is the central chain of $S_e$, since $k_e$ is odd and the sizes $k_{e'}$ are distinct. Likewise $\{x'_1,\ldots,x'_{k_{e+1}}\}$ is the central chain of $S_{e+1}$. Between these two chains $L$ is $\zeta+D_e+E_e+\zeta$.

We list the points of this part that satisfy $F$ or $G$. No point of a copy of $\zeta$ does. In $D_e$, every point other than the first has an immediate predecessor, and every point other than the last (if there is a last one) has an immediate successor. The first point of $D_e$ satisfies $F$, since it follows a copy of $\zeta$; the last point of $D_e$ exists and satisfies $G$ exactly when $a_e<\infty$, since then $b_e=\infty$ and $E_e$ has no first point. Symmetrically, the last point of $E_e$ satisfies $G$, and the first point of $E_e$ exists and satisfies $F$ exactly when $b_e<\infty$. Every point of $E_e$ other than its first point (when it has one) has an immediate predecessor; this includes all points of $E_e$ when $b_e=\infty$, as $\omega^*$ has a greatest point, adjacent to the first point of the final $2$.

So $d_1$ is the first point of $D_e$ or, if $b_e<\infty$, the first point of $E_e$, and $f_2$ is the last point of $E_e$ or, if $a_e<\infty$, the last point of $D_e$. There are four combinations.
\begin{itemize}\tightlist
\item $d_1$ the first point of $D_e$ and $f_2$ the last point of $E_e$. Then $d_2$ is the second point of $D_e$ and $f_1$ the second last point of $E_e$; these exist because $D_e$ begins with two points and $E_e$ ends with two points, also when $h(a_e)=0$ or $h(b_e)=0$. The interval $(d_2,f_1)$ is $U(h(a_e))+V(h(b_e))=M_e$, which is infinite.
\item $d_1$ the first point and $f_2$ the last point of $D_e$, with $a_e<\infty$: then $(d_2,f_1)$ lies in the finite block $D_e$, contrary to~(iv).
\item $d_1$ the first point and $f_2$ the last point of $E_e$, with $b_e<\infty$: likewise contrary to~(iv).
\item $d_1$ the first point of $E_e$ and $f_2$ the last point of $D_e$: then $f_2<d_1$, contrary to~(i).
\end{itemize}
Conversely the points in the first case form an $e$-tuple. Conditions (i)--(iv) are preserved by isomorphisms, which gives the last assertion.
\end{proof}

\subsection{Requirements}

To prove Theorem~\ref{thm:main} we build $L$ and a Turing functional $\Phi$, and meet, for every $e$, the requirement
\[
   \mathcal R_e:\quad
   \text{if $B_e$ is total and is a linear order, then $(\NN,<_e)\not\cong L$,}
\]
together with: for every noncomputable $X$, $\Phi^X\cong L$. The requirement $\mathcal R_e$ is met by the choice of $M_e$. The second condition is verified separately for each interval $M_e$ and for one arbitrary noncomputable oracle.

\section{Informal description}\label{sec:informal}

This section can be read without the formal construction. Fix $e$, and suppose that $B_e$ is a computable presentation of $L$.

\subsection{One requirement, with the interval known}

As in Miller's construction \cite[\S4]{Miller}, we use one interval for each requirement. Suppose we knew the points of $B_e$ that form the $e$-tuple of Lemma~\ref{lem:separators}, and hence the interval $I$ of $B_e$ that corresponds to $M_e$, and that $I$ is infinite. Choose a point $y$ of $I$ and let $a=\pred_I(y)$ and $b=\succc_I(y)$; one of them is infinite. Make $M_e=M(a,b)=U(h(a))+V(h(b))$: a chain of length $h(a)$ (of type $\omega$ if $a=\infty$) followed by a chain of length $h(b)$ (of type $\omega^*$ if $b=\infty$). No point of $U(h(a))$ has $a$ predecessors and no point of $V(h(b))$ has $b$ successors, so $y$ has no possible image, and $B_e\not\cong L$. Both numbers are needed: if $a=b=\infty$, a requirement using only the number of predecessors would have to avoid points with infinitely many predecessors, but $\omega+\omega^*$ has such points. (This shows that both numbers enter this particular obstruction; it is not a claim that no other strategy using one number could work.) The rounding $h$ to an even number is explained in Subsection~\ref{subsec:inf-separators}.

\subsection{Approximating the two numbers}

We do not know $a$ and $b$. Counting the points of $I$ seen so far below and above $y$, and rounding down to even numbers, gives computable nondecreasing approximations $A_s\to h(a)$ and $C_s\to h(b)$, the \emph{bounds}. We build $M_e$ as a growing finite order. Some of its points are \emph{committed} to the left, and they form an initial segment; some are committed to the right, and they form a final segment; new points are inserted only between the two committed parts. Let $\ell$ and $r$ be the numbers of points committed to the left and to the right. We commit a point to the left only if this keeps $\ell\le A_s$, and to the right only if this keeps $r\le C_s$. Then $\ell\le h(a)$ and $r\le h(b)$ always. If every point is eventually committed and $\ell\to h(a)$, $r\to h(b)$, the result is $U(h(a))+V(h(b))$.

\emph{The naive approach.} At each stage add one point at the left end of the uncommitted part and commit it if $\ell<A_s$, and one point at the right end and commit it if $r<C_s$. This makes $\ell\to h(a)$ and $r\to h(b)$. But other strategies insert points into $M_e$ (see the next subsection), and those points may stay uncommitted forever; then the middle can remain infinite, and $M_e$ is $U(h(a))$, followed by an infinite uncommitted part, followed by $V(h(b))$; even a single stranded point would already defeat the exhaustion of $M_e$ by the two committed parts. We must commit every point to one side, without knowing which of $a,b$ is infinite.

\emph{The fix.} Take the uncommitted point $z$ with the least numerical label and save the numbers $u$ and $v$ of points to its left and right. From now on put every new point on one side of $z$: on the left if $X(0)=0$ and on the right if $X(0)=1$. The number of points on the other side of $z$ then stays exactly at its saved value. Wait until the first later visit of this candidate at which $A_s>u$ or $C_s>v$ (the bounds are compared only at its visits).
\begin{itemize}\tightlist
\item If the bound on the other side exceeds the saved number on that side, there is room on that side for $z$ and every point beyond it: commit $z$ and all uncommitted points on that side of $z$ to that side. The new committed number is the saved number plus one, which is at most the bound. Then choose a new $z$; an uncommitted point remains, since the points inserted on the receiving side since the last snapshot remain uncommitted.
\item If only the bound on the side receiving the new points exceeds its saved number, this comparison does not show that there is room for $z$ on that side, since its count there has grown; so $z$ is not committed. Keep $z$, save its current numbers $u,v$, and put the new points on the side given by $X(1)$; and so on with $X(2),X(3),\ldots$. The period during which the side is given by $X(j)$ is the \emph{round} $j$ of $z$.
\end{itemize}
If both bounds exceed their saved numbers, we use the first case. Since one of $a,b$ is infinite, each round ends after finitely many stages.

\emph{Why $z$ is eventually committed.} Suppose $z$ is never committed. In round $j$ the side receiving points is given by $X(j)$, and the round ends at the first later visit of the candidate at which one bound exceeds its saved number. Only the bound on the receiving side can do so, since otherwise $z$ would be committed. So the first bound to exceed its saved number tells us $X(j)$. We arrange that exactly four new points enter $M_e$ at every stage, whichever strategy acts. Hence the number of points added during round $j$ is computable from the stages at which the round starts and ends (in the stage in which $z$ is chosen only two new points are inserted before $z$ is chosen, so this stage is counted with two points less), and so are the saved numbers of round $j+1$. Since the bounds are computable, this computes $X$ from finitely many numbers. As $X$ is noncomputable, $z$ is committed after finitely many rounds. Choosing the uncommitted point with the least numerical label each time, every point is eventually committed.

\subsection{Guessing the tuple}

We cannot recognize the points of $B_e$ that form the $e$-tuple. A candidate is a sequence $i$ of natural numbers, and the condition that $B_e$ is total and a linear order and that $i$ is an $e$-tuple of $B_e$ (including that its interval $I_i$ is infinite) is uniformly $\Pi^0_2$. A computable schedule visits one candidate at each stage and visits $i$ infinitely often exactly when the condition holds for $i$. Smaller candidates have higher priority. If $B_e\cong L$, the $e$-tuple of $B_e$ is the only candidate satisfying the condition (Lemma~\ref{lem:separators}), so it is the least candidate visited infinitely often.

Each \emph{active} candidate $i$ (one that has been visited and not initialized since) keeps a finite \emph{list} of points of $M_e$ and a marked \emph{gap} between two consecutive points of its list. The lists of all larger active candidates lie inside that gap, so the finite order $M_e$ has the form
\[
 \Gamma^-_1\Gamma^-_2\cdots\Gamma^-_m\Gamma^+_m\cdots\Gamma^+_2\Gamma^+_1 ,
\]
where $\Gamma^-_l$ and $\Gamma^+_l$ are the parts of the list of the $l$-th candidate before and after its gap. When $i$ is visited, the lists of all larger active candidates are added to the list of $i$, and all larger candidates are \emph{initialized}: their commitments and parameters are discarded. While its pivot $z$ is defined, the candidate $i$ places its own new points next to $z$ and puts its gap among them, on the side of $z$ given by the current bit of $X$. So the points added by larger active candidates go to the same side of $z$ as the points of $i$, and the saved number on the other side of $z$ stays exact.

When $i$ starts after an initialization, the points of the lists of smaller candidates form a left \emph{margin} and a right margin of $i$, of sizes $p_L$ and $p_R$. These points are part of the interval and $i$ cannot move them, so $i$ counts them as committed: $\ell$ starts at $p_L$ and $r$ at $p_R$. This is consistent with $\ell\le h(a)$ and $r\le h(b)$ only if $p_L\le h(a)$ and $p_R\le h(b)$. The split $p=p_L+p_R$ depends on $X$ through the sides chosen earlier, but $p$ itself does not: the size of each list depends only on the schedule, because four points enter at every stage and lists move only to smaller candidates. Every list has a size divisible by four, so $h(p)=p$. So we choose $y$ with at least $p$ points of $I_i$ on each side. Then $h(a),h(b)\ge p\ge p_L,p_R$, whatever $X$ is.

If some candidate is visited infinitely often, the least such candidate is initialized only finitely often, and after its last initialization the argument of the previous subsection applies to it: $M_e$ becomes $U(h(a))+V(h(b))$. If no candidate is visited infinitely often, every point moves only to smaller candidates, so it eventually stays in one list. Infinitely many of these final lists are nonempty, each is finite with points on both sides of its last gap, and they are nested. The result has type $\omega+\omega^*$, whatever $X$ is, and in this case we define $M_e=M(\infty,\infty)=\omega+\omega^*$. In both cases $M_e$ is determined by the schedule and by $B_e$ alone, without $X$.

\subsection{Recognizing the interval in a scattered order}\label{subsec:inf-separators}

The order $L$ must be scattered, so the separators $S_e$ cannot use copies of $\eta$. They consist of a central chain with an odd number $k_e$ of points, flanked by copies of $\zeta$, which have no endpoints, and by two further points on each side. A central chain is a whole block. The two points after $S_e$'s second copy of $\zeta$ join the left part $U(h(a_e))$ of $M_e$ in one block, and the two points before the first copy of $\zeta$ of $S_{e+1}$ join the right part $V(h(b_e))$. If, say, $a_e$ is finite, the block $D_e$ formed by these two points and $U(h(a_e))$ has $2+h(a_e)$ points, an even number; without the rounding $h$ it could have an odd number and imitate a central chain. With the rounding, the central chains are the only finite blocks of odd size, so the lengths $k_e$ identify the separators. The two caps are then recognized as the only pairs next to the infinite interval whose outer points have no immediate predecessor (on the left) and no immediate successor (on the right); a copy of $\zeta$ supplies no such point (Lemma~\ref{lem:separators}).

\subsection{\texorpdfstring{Outline of the proof of Theorem~\ref{thm:pac}}{Outline of the proof of Theorem 1.2}}

\emph{Cuts and trees.} For a linear order $Q$ with a least and a greatest point, a cut is an initial segment that contains the least point and not the greatest. For a nonempty computable tree $T$ without dead ends (the empty set is vacuously a tree without dead ends but has no paths), the strings $\sigma$ with $\sigma0\in T$ and $\sigma1\in T$, ordered by the midpoints of their dyadic intervals, together with two new endpoints, form a computable order $Q(T)$ whose cuts correspond to the paths of $T$, preserving order and Turing degree. The isolated paths correspond to the cuts $\{x:x\le c\}$ where $c$ has an immediate successor, so $L(T)$ is isomorphic to the order $\Adj(Q(T))$ of adjacent pairs of $Q(T)$. Conversely, every computable order $Q$ with endpoints has a computable tree whose paths are its cuts (Section~\ref{sec:cuts}).

\emph{From $\Adj(Q)$ back to $Q$.} Passing from $Q$ to $\Adj(Q)$ shrinks every finite block of $m\ge2$ points to $m-1$ points, keeps the infinite blocks and deletes the blocks with one point. Going back from $L\cong\Adj(Q)$ to a scattered $Q$ with endpoints, the finite blocks grow by one point, and blocks with one point can appear only where neither neighbouring block has the facing endpoint: between $D_e$ and $E_e$ when $a_e=b_e=\infty$, and at the end. This leads to the orders of form $\cP_r$ in Section~\ref{sec:pac}.

\emph{Reading directions.} In a computable presentation of such an order, the interval for $e$ is located by a $\Pi^0_2$ tuple test as before. If $a_e=\infty$ and the cut just after the left part of that interval is computable, one can compute an increasing sequence in the interval, which proves $a_e=\infty$; similarly on the right. These proofs form a $\Sigma^0_3$ relation choosing, for some $e$, a side that is infinite. A diagonalization (Lemma~\ref{lem:directions}) shows that every sound $\Sigma^0_3$ relation of this kind misses infinitely many $e$ for which no candidate is visited infinitely often; for those $e$ both sides are infinite. So infinitely many cuts are not computable.

\emph{The order $K$.} Running the construction with the computable sequence $Y(j)=j\bmod 2$ in place of $X$ gives computable intervals. The analysis of Section~\ref{sec:verification} goes through, except that one point $z$ may now stay uncommitted forever; then the interval is $\omega+1+\omega^*$. The order $K$ built from these intervals has a computable presentation and has form $\cP_1$. If $K$ or $K+1$ were $L(T)$ for a PAC tree $T$, then $Q(T)$ would be a computable presentation of an order of form $\cP_2$ all of whose cuts are computable, which the previous paragraph rules out.

\section{The construction}\label{sec:construction}

Fix $e$; the constructions for different $e$ are independent, and we usually suppress $e$. The construction has a part that uses no oracle (Subsection~\ref{subsec:computable}), which determines $M_e$, and a part that uses the oracle $X$ only to choose sides (Subsection~\ref{subsec:oracle}).

\subsection{The part without an oracle}\label{subsec:computable}

\smallskip\noindent\textit{Candidates and the condition $\Theta$.} A \emph{candidate} is a sequence $i$ of $k_e+4+k_{e+1}$ distinct natural numbers, written $i=(x_1,\ldots,x_{k_e},d_1,d_2,f_1,f_2,x'_1,\ldots,x'_{k_{e+1}})$ as in Definition~\ref{def:tuple}. We fix, uniformly in $e$, a computable listing of all candidates without repetitions, in order type $\omega$, and identify a candidate with its position in the list; a smaller candidate has higher priority. For a candidate $i$ let $I_i=\{x: d_2<_ex<_ef_1\}$.

Let $R(i,n,t)$ be the following computable relation. Put $D_n=\{0,\ldots,n\}\cup\operatorname{ran}(i)$. Then $R(i,n,t)$ holds if
\begin{enumerate}\tightlist
\item[(a)] $\varphi_e(\langle x,y\rangle)$ converges within $t$ steps with value in $\{0,1\}$ for all $x,y\in D_n$, and $<_e$ is a strict linear order on $D_n$;
\item[(b)] the entries of $i$ are in the order of Definition~\ref{def:tuple}(i), and for every pair of entries required to be adjacent by Definition~\ref{def:tuple}(ii), no element of $D_n$ lies strictly between them;
\item[(c)] for every entry $x$ required to satisfy $F$ by Definition~\ref{def:tuple}(iii) and every $z\in D_n$ with $z<_ex$, there is $w\le t$ such that the comparisons of $w$ with $z$ and $x$ converge within $t$ steps and $z<_ew<_ex$; and, dually, for every entry $x$ required to satisfy $G$ and every $z\in D_n$ with $x<_ez$, there is such a $w$ with $x<_ew<_ez$;
\item[(d)] there are $n$ distinct $w\le t$ whose comparisons with $d_2$ and $f_1$ converge within $t$ steps and which lie in $I_i$.
\end{enumerate}
If $R(i,n,t)$ holds then $R(i,n,t')$ holds for all $t'\ge t$. Let $\Theta(i)$ be $\forall n\,\exists t\,R(i,n,t)$; this is uniformly $\Pi^0_2$. Then $\Theta(i)$ holds if and only if $B_e$ is total and a linear order and $i$ is an $e$-tuple in $(\NN,<_e)$. Indeed, every pair of numbers, and every possible interpolant, lies in some $D_n$. A failure of totality, of a law of linear order, of the order of the entries or of an adjacency involves finitely many numbers, all in some $D_n$, and then (a) or (b) fails for that $n$ and every $t$ (for a failure of totality, because some comparison never produces a value in $\{0,1\}$: the program either diverges or halts with a different value). Given (a) and (b) for all $n$, condition (c) for all $n$ says exactly that the entries satisfy $F$ and $G$ as required, and (d) for all $n$ says that $I_i$ is infinite.

\smallskip\noindent\textit{The schedule.} For a candidate $i$ and a number $r$ let $\theta(i,r)$ be the greatest $m\le r$ such that $R(i,n,r)$ holds for all $n<m$. By the monotonicity of $R$ in $t$, $\theta(i,r)$ is nondecreasing in $r$, and it is unbounded if and only if $\Theta(i)$ holds. We use a queue, and the same counter for the steps of the queue and the stages of the construction. At step $r$, first append $r$ to the end of the queue, then append, in increasing order, every $i\le r$ with $\theta(i,r)>\theta(i,r')$ for all $r'<r$ (for $r=0$ the condition is vacuous, so the candidate $0$ is appended twice at step $0$; this convention is fixed, and the arguments use only that every appended entry is eventually removed). Then remove the first entry of the queue and call it $i_r$. The queue is never empty at that point, and since one entry is removed at every step, every appended entry is eventually removed. We say that $i$ is \emph{visited} at stage $s$, and that $s$ is an \emph{$i$-stage}, if $i_s=i$; $i$ is \emph{initialized} at stage $s$ if $i_s<i$. A \emph{run} of $i$ is a maximal set of $i$-stages with no stage between two of them at which $i$ is initialized. Thus the runs of $i$ are separated by the stages at which $i$ is initialized; the first run begins at the first $i$-stage, the candidate $0$ is never initialized and has just one run, and if $i$ is initialized only finitely often the last run is infinite or has a last $i$-stage.

\begin{lemma}\label{lem:schedule}
A candidate $i$ is visited at infinitely many stages if and only if $\Theta(i)$ holds.
\end{lemma}
\begin{proof}
If $\Theta(i)$ holds, $\theta(i,\cdot)$ is unbounded, so $i$ is appended at infinitely many steps, and each entry is eventually removed. If $\Theta(i)$ fails, $\theta(i,\cdot)$ is bounded, so $i$ is appended only finitely often by the second clause, and once by the first clause.
\end{proof}

\smallskip\noindent\textit{Sizes.} Define $\sigma_s(i)$ for all candidates $i$ by $\sigma_0(i)=0$ and, if $i=i_s$,
\[
\begin{gathered}
 \sigma_{s+1}(i)=4+\sum_{i'\ge i}\sigma_s(i'),\\ \sigma_{s+1}(i')=0\ (i'>i),\qquad \sigma_{s+1}(i')=\sigma_s(i')\ (i'<i).
\end{gathered}
\]
Then $\sum_{i'}\sigma_{s+1}(i')=4(s+1)$, and every $\sigma_s(i')$ is divisible by $4$. A candidate $i'$ is \emph{active} at the end of stage $s$ if $\sigma_{s+1}(i')>0$, that is, if $i'$ has been visited and not initialized since its last visit. For an $i$-stage $s$ let
\[
 p=p(i,s)=\sum_{i'<i}\sigma_s(i').
\]
Then $p$ is divisible by $4$, so $h(p)=p$. If $s<s'$ are $i$-stages and $i$ is not initialized at any stage in $(s,s')$, then $p(i,s)=p(i,s')$, since $\sigma(i')$ for $i'<i$ changes only at stages at which some $i''\le i'$ is visited, and such a stage initializes $i$.

\smallskip\noindent\textit{The point $y_i$ and the bounds.} Each candidate $i$ has a parameter $y_i$, undefined at the start and whenever $i$ is initialized. At an $i$-stage $s$ let $m(s)$ be the greatest $m\le s$ such that $\varphi_e(\langle x,x'\rangle)$ converges within $s$ steps, with value in $\{0,1\}$, for all $x,x'\le m$, and let $m(s)=-1$ if there is no such $m$ (this happens exactly when the computation on the pair $(0,0)$ has not produced a value in $\{0,1\}$ within $s$ steps; partiality of $\varphi_e$ elsewhere does not cause it). Call the stage \emph{usable} if $m(s)\ge0$, $d_2,f_1\le m(s)$, and $<_e$ is a strict linear order on $\{0,\ldots,m(s)\}$; here $x<_ex'$ means that the value of $\varphi_e(\langle x,x'\rangle)$ is $1$. At a usable stage let $I_i[s]=I_i\cap\{0,\ldots,m(s)\}$; the set $I_i[s]$ is not defined at the other stages, which play no role in the choice of $y_i$ or of the bounds below. Once $y_i$ is defined, it is not changed until $i$ is next initialized. If $y_i$ is undefined and the stage is usable, let $y_i$ be the numerically least $x\in I_i[s]$ with at least $p$ elements of $I_i[s]$ below $x$ and at least $p$ above $x$, if there is one. Define $A_s$ and $C_s$ at $i$-stages $s$ as follows. If $y_i$ is undefined after this (in particular at every $i$-stage before the first usable one of the run), $A_s=C_s=p$. Otherwise let $\alpha_s$ be the maximum of $p$ and of the numbers of elements of $I_i[s']$ below $y_i$, over the usable $i$-stages $s'\le s$ since $y_i$ was defined (the stage at which $y_i$ was defined included), let $\gamma_s$ be defined in the same way with ``above'', and put $A_s=h(\alpha_s)$ and $C_s=h(\gamma_s)$.

The sequences $(i_s)$, $(\sigma_s)$, $(A_s)$, $(C_s)$ and the stage values of the parameters $y_i$ (with a symbol for ``undefined'') are computable, uniformly in $e$. The limit value of $y_i$ is never read by the construction, only its stage values.

\begin{lemma}\label{lem:bounds}
\begin{enumerate}\tightlist
\item[(1)] On the $i$-stages of one run of $i$, $A_s$ and $C_s$ are even, nondecreasing and at least $p$.
\item[(2)] Suppose some candidate is visited infinitely often, and let $i^*$ be the least one. Then $i^*$ is initialized at only finitely many stages. Let $s^*$ be the first $i^*$-stage after the last of them, or the first $i^*$-stage if there is no such stage (this is the case if $i^*=0$); so the $i^*$-stages from $s^*$ on form the last run of $i^*$. Then $y=y_{i^*}$ is defined at some $i^*$-stage $\ge s^*$ and never changes afterwards, and with $a=\pred_{I_{i^*}}(y)$ and $b=\succc_{I_{i^*}}(y)$ we have $a,b\ge p(i^*,s^*)$, $a=\infty$ or $b=\infty$, and on the $i^*$-stages $s\ge s^*$ (including those before $y$ is defined, at which $A_s=C_s=p(i^*,s^*)$), $A_s\le h(a)$, $C_s\le h(b)$, $A_s\to h(a)$ and $C_s\to h(b)$ in $\bar\omega$.
\end{enumerate}
\end{lemma}
\begin{proof}
(1) The values of $h$ are even, $\alpha_s$ and $\gamma_s$ are nondecreasing and at least $p$, $h$ is nondecreasing, and $h(p)=p$.

(2) Every $i'<i^*$ is visited only finitely often, so $i^*$ is initialized finitely often. By Lemma~\ref{lem:schedule}, $\Theta(i^*)$ holds, so $B_e$ is total and a linear order and $I_{i^*}$ is infinite. Hence $m(s)\to\infty$, every large $i^*$-stage is usable, and some usable $i^*$-stage $s\ge s^*$ sees at least $2p+1$ elements of $I_{i^*}$, the middle one of which qualifies; so $y$ is defined. As $y$ has at least $p$ elements of $I_{i^*}$ on each side, $a,b\ge p$; as $I_{i^*}$ is infinite, $a=\infty$ or $b=\infty$. Since $<_e$ is a linear order, the number of elements of $I_{i^*}[s]$ below $y$ is at most $a$ and tends to $a$; with $p\le a$ this gives $\alpha_s\le a$ and $\alpha_s\to a$, hence $A_s\le h(a)$ and $A_s\to h(a)$. At the $i^*$-stages $s\ge s^*$ before $y$ is defined, $A_s=p=h(p)\le h(a)$, since $h$ is nondecreasing. Likewise for $C_s$.
\end{proof}

\smallskip\noindent\textit{The interval $M_e$.} If some candidate is visited infinitely often, let $i^*$, $a$, $b$ be as in Lemma~\ref{lem:bounds}(2) and put $(a_e,b_e)=(a,b)$. Otherwise put $(a_e,b_e)=(\infty,\infty)$. In both cases $a_e=\infty$ or $b_e=\infty$, and $M_e=M(a_e,b_e)$ is infinite. This defines $L=\sum_e(S_e+M_e)$. The definition does not involve an oracle, and the construction below does not decide which case holds. Let $Z$ be the set of $e$ for which no candidate is visited infinitely often. Since $e\in Z$ if and only if $\Theta_e(i)$ fails for every candidate $i$ of $e$ (we now display the dependence on $e$), and $\Theta_e(i)$ is uniformly $\Pi^0_2$, the set $Z$ is $\Pi^0_3$.

\subsection{\texorpdfstring{The construction relative to $X$}{The construction relative to X}}\label{subsec:oracle}

Fix $X\in 2^\omega$. We build a linear order $M^X=M^X_e$ on $\NN$ in stages; $M^X[s]$ denotes the finite order at the end of stage $s$. At stage $s$ the four numbers $4s,4s+1,4s+2,4s+3$ (the \emph{new numbers}) are inserted, and the order between numbers already present is never changed. For a number $x$ present at a given moment, the \emph{counts} of $x$ are the numbers of points of the current finite order to the left and to the right of $x$.

\smallskip\noindent\textit{Lists and gaps.} Each active candidate $i'$ has a finite set $\Gamma_{i'}$ of numbers, its \emph{list}, and at the end of each stage a \emph{gap} $(g^-_{i'},g^+_{i'})$: two elements of $\Gamma_{i'}$ that are consecutive in $\Gamma_{i'}$. By Lemma~\ref{lem:form} below, if $i_1<\cdots<i_m$ are the active candidates at the end of a stage $s$, then
\begin{equation}\label{eq:nested}
\begin{gathered}
 M^X[s]=\Gamma^-_1\Gamma^-_2\cdots\Gamma^-_m\Gamma^+_m\cdots\Gamma^+_2\Gamma^+_1,\\ \Gamma^-_l=\{x\in\Gamma_{i_l}:x\le g^-_{i_l}\},\quad \Gamma^+_l=\{x\in\Gamma_{i_l}:x\ge g^+_{i_l}\},
\end{gathered}
\end{equation}
where the comparisons are those of $M^X[s]$. For an active candidate $i$, the \emph{left margin} of $i$ is the set of points of lists $\Gamma_{i'}$, $i'<i$, to the left of $\Gamma_i$, and the \emph{right margin} is the set of those to the right.

\smallskip\noindent\textit{Commitments and parameters.} An active candidate $i$ has two disjoint subsets $\lambda_i,\rho_i\subseteq\Gamma_i$, the points \emph{committed to the left} and \emph{to the right}; we show that $\lambda_i$ is an initial segment and $\rho_i$ a final segment of $\Gamma_i$. Let $\mu_i=\Gamma_i\setminus(\lambda_i\cup\rho_i)$ be the uncommitted points, and let
\[
 \ell_i=|\text{left margin of }i|+|\lambda_i|,\qquad r_i=|\text{right margin of }i|+|\rho_i| .
\]
By Lemma~\ref{lem:form}, the points of $\Gamma_i$ appear in the order $\lambda_i,\mu_i,\rho_i$. The lists of the active candidates $k>i$ are not subsets of $\mu_i$ (the lists of the active candidates partition the order), but they lie strictly inside the gap of $i$, hence between two points of $\mu_i$. So the points of the lists $\Gamma_{i'}$ with $i'\ge i$, $i'$ active, appear in the order $\lambda_i,\hat\mu_i,\rho_i$, where $\hat\mu_i=\mu_i\cup\bigcup\{\Gamma_k:k>i\text{ active}\}$ is the \emph{middle segment} of $i$; at the end of an $i$-stage there is no active $k>i$, so then $\hat\mu_i=\mu_i$. The \emph{left end} of $\mu_i$ is the position immediately to the right of the left margin and $\lambda_i$, and the \emph{right end} is the position immediately to the left of $\rho_i$ and the right margin; if $\mu_i$ is empty the two positions coincide.

The candidate $i$ also has a parameter $z_i\in\mu_i$, which may be undefined, and, while $z_i$ is defined, a number $j_i$, the \emph{round} of $z_i$, and two saved counts $u_i,v_i$. For a bit $c$, the \emph{$c$-side} of $z_i$ is its left side if $c=0$ and its right side if $c=1$. Initializing $i$ makes $\Gamma_i$, the gap, $\lambda_i$, $\rho_i$, $z_i$, $j_i$, $u_i$, $v_i$ and $y_i$ undefined.

\smallskip\noindent\textit{Instructions at stage $s$.} Let $i=i_s$, and let $A=A_s$ and $C=C_s$ be the bounds of Subsection~\ref{subsec:computable}. No other candidate acts at stage $s$.

\emph{Step 0.} For every active $i'>i$, add $\Gamma_{i'}$ to $\Gamma_i$ and initialize $i'$ (if $i$ is not active, $\Gamma_i$ is first set to $\emptyset$; this is done also when there is no active $i'>i$, so that an empty list is opened at the first activation of $i$ in every case). If $i$ was not active at the start of the stage, then $\lambda_i=\rho_i=\emptyset$ and $z_i$ is undefined. The added points become uncommitted points of $\Gamma_i$. The gap of $i$ is discarded. If $\Gamma_i$ is still empty, the place of $\mu_i$ is the \emph{slot between the margins} of $i$: the gap of the greatest active candidate $i'<i$, or the empty position of the empty order if there is none. (All candidates above $i$ are logically initialized at stage $s$ by the definition of initialization; physical work is needed only for the active ones.)

\emph{Step 1.} If $z_i$ is defined, let $c=X(j_i)$, so that $1-c$ denotes the other side.
\begin{itemize}\tightlist
\item If the bound on the $(1-c)$-side exceeds the saved count on that side (that is, $C>v_i$ if $c=0$, or $A>u_i$ if $c=1$), commit $z_i$ and every point of $\mu_i$ on the $(1-c)$-side of $z_i$ to that side, and make $z_i$ undefined.
\item Otherwise, if the bound on the $c$-side exceeds the saved count on that side ($A>u_i$ if $c=0$, or $C>v_i$ if $c=1$), increase $j_i$ by one and let $(u_i,v_i)$ be the current counts of $z_i$.
\item Otherwise do nothing.
\end{itemize}

\emph{Step 2.} If $z_i$ is undefined after Step~1, insert $4s$ at the left end of $\mu_i$ and then $4s+1$ at the right end of $\mu_i$ (so that $4s$ precedes $4s+1$), and add both to $\Gamma_i$. If $\ell_i<A$, add $4s$ to $\lambda_i$; if $r_i<C$, add $4s+1$ to $\rho_i$. If $\mu_i$ is now nonempty, let $z_i$ be its least element as a number, let $j_i=0$, and let $(u_i,v_i)$ be the current counts of $z_i$.

\emph{Step 3.} Let $\nu$ be the set of new numbers not inserted in Step~2 ($4s+2,4s+3$ if Step~2 was carried out, all four otherwise). If $z_i$ is defined, insert $\nu$, in increasing order, as a block of consecutive points immediately on the $X(j_i)$-side of $z_i$. If $z_i$ is undefined, then $\mu_i$ is empty, and we insert $\nu$, in increasing order, at its place. Add $\nu$ to $\Gamma_i$ and to $\mu_i$. The new gap of $i$ consists of the first two numbers of $\nu$.

This ends stage $s$. Every step consists of finitely many insertions and changes of parameters, so $M^X[s]$ is computable from $X$ uniformly in $s$ and $e$, for every $X$; the oracle is used only through the bits $X(j_i)$.

\subsection{The presentation}\label{subsec:presentation}

Let $\Phi_0^X$ be the following linear order on $\NN$. Use the elements $\langle 2e,n\rangle$ for $S_e$, with a computable presentation of $S_e$ (the integers, in a computable enumeration without repetitions, for the two copies of $\zeta$, and the indicated finite chains), and the elements $\langle 2e+1,n\rangle$ for $M^X_e$, where $\langle 2e+1,n\rangle$ stands for the number $n$ of the construction for $e$. Compare two elements by their first coordinates, in the order $0<1<2<\cdots$ of the summands $S_0,M_0,S_1,\ldots$, and two elements with the same first coordinate within the summand; for $M^X_e$, run the construction for $e$ until both numbers are present. Comparisons are never revised, so $\Phi_0^X$ is a total $X$-computable linear order for every $X$, uniformly in $X$. Finally define a permutation $\pi_X$ of $\NN$ by $\pi_X(2n)=2n$ and $\pi_X(2n+1)=2n+1$ if
\[
 2n<2n+1\text{ in }\Phi_0^X\iff X(n)=1,
\]
and $\pi_X(2n)=2n+1$, $\pi_X(2n+1)=2n$ otherwise. Let $\Phi^X$ be the image of $\Phi_0^X$ under $\pi_X$: $\pi_X(x)<\pi_X(x')$ in $\Phi^X$ if and only if $x<x'$ in $\Phi_0^X$. In both cases $2n<2n+1$ in $\Phi^X$ if and only if $X(n)=1$.

\section{\texorpdfstring{Verification of Theorem~\ref{thm:main}}{Verification of Theorem 1.1}}\label{sec:verification}


\begin{proposition}\label{prop:no-computable}
For every $e$, the requirement $\mathcal R_e$ is met. Hence $L$ has no computable presentation.
\end{proposition}
\begin{proof}
Suppose $B_e$ is total and $(\NN,<_e)\cong L$. By Lemma~\ref{lem:separators}, $(\NN,<_e)$ has exactly one $e$-tuple, and its interval corresponds to $M_e$ under every isomorphism; it is infinite. So $\Theta(i)$ holds for exactly one candidate $i$, namely this $e$-tuple. By Lemma~\ref{lem:schedule} this $i$ is the only candidate visited infinitely often, so it is $i^*$, and $M_e=M(a,b)$ with $a=\pred_{I_{i^*}}(y)$ and $b=\succc_{I_{i^*}}(y)$ for the point $y=y_{i^*}$ of Lemma~\ref{lem:bounds}(2). An isomorphism $(\NN,<_e)\cong L$ maps $I_{i^*}$ onto $M_e$ and preserves $\pred$ and $\succc$ computed inside these intervals, so the image of $y$ is a point of $M(a,b)$ with $a$ predecessors and $b$ successors in $M(a,b)$. This contradicts Lemma~\ref{lem:rank}.
\end{proof}


\begin{lemma}\label{lem:form}
For every $X$ and $s$, at the end of stage $s$:
\begin{enumerate}\tightlist
\item[(1)] $M^X[s]$ consists of the numbers $0,\ldots,4s+3$; the active candidates are those with $\sigma_{s+1}(i')>0$, and $|\Gamma_{i'}|=\sigma_{s+1}(i')$ for each of them; the lists of the active candidates partition $M^X[s]$;
\item[(2)] the order has the form \eqref{eq:nested}, and every $\Gamma^-_l$ and every $\Gamma^+_l$ is nonempty;
\item[(3)] for every active $i'$, the points of $\Gamma_{i'}$ appear in the order $\lambda_{i'},\mu_{i'},\rho_{i'}$; the gap of $i'$ consists of two elements of $\mu_{i'}$; and $z_{i'}\in\mu_{i'}$ if $z_{i'}$ is defined.
\end{enumerate}
In particular, for an active $i$, the left margin of $i$ is $\Gamma^-_1\cdots\Gamma^-_{l-1}$ and the right margin is $\Gamma^+_{l-1}\cdots\Gamma^+_1$, where $i=i_l$, and the points of all lists $\Gamma_{i'}$ with $i'>i$ lie strictly between $g^-_i$ and $g^+_i$.
\end{lemma}
\begin{proof}
By induction on $s$; the case before stage $0$ is the empty order. Let $i=i_s$ and assume the lemma at the end of stage $s-1$. In Step~0, the lists $\Gamma_{i'}$ with $i'>i$ lie strictly inside the gap of $i$ if $i$ is active, and otherwise strictly inside the gap of the greatest active candidate below $i$ (or form the whole order, if there is none), by~(2). So after Step~0 the order is $\Gamma^-_1\cdots\Gamma^-_{l-1}\,\Gamma_i\,\Gamma^+_{l-1}\cdots\Gamma^+_1$, where $i_1<\cdots<i_{l-1}$ are the active candidates below $i$, with $\Gamma_i$ an interval, and $|\Gamma_i|=\sum_{i'\ge i}\sigma_s(i')$. If $i$ was active, the added points lay between $g^-_i$ and $g^+_i$, which belong to $\mu_i$, so the order $\lambda_i,\mu_i,\rho_i$ is kept; if $i$ was not active, $\Gamma_i=\mu_i$. If $z_i$ is undefined at the start of the stage, Step~1 is skipped. Otherwise Step~1 does one of three things. It may do nothing, or it may increase $j_i$ and reset $(u_i,v_i)$; then $\lambda_i,\mu_i,\rho_i$ and $z_i\in\mu_i$ are unchanged, so $z_i$ stays defined and stays in $\mu_i$. Or it moves to $\rho_i$ the point $z_i$ and all points of $\mu_i$ to its right (these form a final segment of $\mu_i$), or to $\lambda_i$ the point $z_i$ and all points of $\mu_i$ to its left (an initial segment of $\mu_i$); then the order $\lambda_i,\mu_i,\rho_i$ is kept and $z_i$ becomes undefined. Step~2 is carried out exactly when $z_i$ is undefined after Step~1, that is, when $z_i$ was undefined at the start of the stage or was cleared in Step~1; otherwise $z_i$ is kept and Step~2 is skipped. Step~2 inserts one number at each end of the slot of $\mu_i$ (between $\lambda_i$ and $\rho_i$; if $\mu_i$ is empty the two numbers go into its place, the first before the second) and may add it to $\lambda_i$ or $\rho_i$, as the bounds allow; this keeps $\lambda_i$ an initial segment and $\rho_i$ a final segment of $\Gamma_i$, since the number is inserted at the corresponding boundary of $\mu_i$ (also when $\lambda_i$ or $\rho_i$ is empty); a new $z_i$ is chosen, in $\mu_i$, only if $\mu_i$ is then nonempty. Step~3 inserts a block of consecutive points next to $z_i\in\mu_i$, or at the place of the empty $\mu_i$, and adds it to $\mu_i$; so (3) holds for $i$. All insertions of stage $s$ are made in the slot of $i$ between its outer margins (possibly at an end of $\Gamma_i$), so the other lists are unchanged and (2) holds with the new gap of $i$: its two points are consecutive in $\Gamma_i$, at least one point of $\Gamma_i$ lies on each side of the gap, and nothing lies inside it. Exactly four numbers are inserted, so $|\Gamma_i|=\sigma_{s+1}(i)$. Every $i'>i$ is initialized at stage $s$ and has $\sigma_{s+1}(i')=0$; Step~0 discards the stored data of those that were active. This proves (1)--(3).
\end{proof}


\begin{lemma}\label{lem:held}
Let $i$ be a candidate and let $s_0$ be a stage at which $(u_i,v_i)$ is set, in Step~1 or in Step~2, with $z_i=z$ and $j_i=j$. Let $t>s_0$ be an $i$-stage such that $i$ is not initialized at any stage in $(s_0,t]$, and Step~1 changes neither $z_i$ nor $j_i$ at any $i$-stage in $(s_0,t)$. Then at the beginning of Step~1 of stage $t$:
\begin{enumerate}\tightlist
\item[(1)] every point inserted after $(u_i,v_i)$ was set lies on the $X(j)$-side of $z$;
\item[(2)] the number of these points is
\[
 q=4(t-s_0)-\begin{cases}2&\text{if $(u_i,v_i)$ was set in Step~2 (so $j=0$),}\\ 0&\text{if it was set in Step~1;}\end{cases}
\]
\item[(3)] the count of $z$ on the $(1-X(j))$-side equals the saved count on that side, and the count on the $X(j)$-side equals the saved count plus $q$.
\end{enumerate}
\end{lemma}
\begin{proof}
Points are never removed and never reordered, so (3) follows from (1) and (2). The points inserted after $(u_i,v_i)$ was set and before Step~1 of stage $t$ are: the points inserted in Step~3 of stage $s_0$; the points inserted at the $i$-stages in $(s_0,t)$; and the points inserted at the stages in $(s_0,t)$ visiting some $i'\ne i$.

At stage $s_0$ after $(u_i,v_i)$ is set, and at the $i$-stages in $(s_0,t)$ after Step~1, we have $z_i=z$ and $j_i=j$; so Step~2 is not carried out at the latter stages, and Step~3 inserts the new numbers immediately on the $X(j)$-side of $z$. At a stage in $(s_0,t)$ visiting $i'\ne i$ we have $i'>i$, since $i$ is not initialized. By Lemma~\ref{lem:form}, at the start of that stage the points of the lists $\Gamma_{i''}$, $i''>i$, lie strictly inside the gap of $i$, and so does the place of $\mu_{i'}$ if $\Gamma_{i'}$ is empty after Step~0; all insertions of that stage are made in the slot of $i'$ between its outer margins (possibly at an end of $\Gamma_{i'}$, or at the place of an empty $\mu_{i'}$), and this slot lies strictly inside the gap of $i$. That gap was set in Step~3 of the last $i$-stage before, and its two points lie on the $X(j)$-side of $z$. This proves (1).

Every stage inserts exactly four numbers. At stage $s_0$, two of them precede the setting of $(u_i,v_i)$ if it is set in Step~2, and none if it is set in Step~1. The stages $s_0+1,\ldots,t-1$ contribute four each, and at stage $t$ Step~1 precedes all insertions. This proves (2).
\end{proof}


\begin{lemma}\label{lem:frozen}
Let $i$ be a candidate. Within one run of $i$ (the first and the last included), the margins of $i$ do not change, $\lambda_i$ and $\rho_i$ only grow, and at the end of every $i$-stage $s$ of the run we have $\ell_i\le A_s$ and $r_i\le C_s$.
\end{lemma}
\begin{proof}
The margins consist of points of lists $\Gamma_{i'}$, $i'<i$, which change only at stages visiting some $i''\le i'$; such a stage initializes $i$. Points leave $\lambda_i$ or $\rho_i$ only when $i$ is initialized. At the first $i$-stage of a run (after an initialization, or the first $i$-stage if there is none), $i$ is not active at the start of the stage, so $\lambda_i=\rho_i=\emptyset$ after Step~0 and $\ell_i,r_i$ are at most $p\le A_s,C_s$, by Lemma~\ref{lem:bounds}(1). In Step~1, if $X(j_i)=0$ and $C>v_i$, then after the step the right margin and $\rho_i$ together consist of the old pivot $z_i$ (its value before Step~1 clears it) and all points to its right, so $r_i=v_i+1\le C$ by Lemma~\ref{lem:held}(3); the case $X(j_i)=1$, $A>u_i$ is symmetric. Step~2 increases $\ell_i$ only if $\ell_i<A$, and $r_i$ only if $r_i<C$. Since $A_s$ and $C_s$ are nondecreasing on the $i$-stages of a run, the inequalities persist.
\end{proof}


\begin{lemma}\label{lem:decode}
Let $X$ be noncomputable, suppose some candidate is visited infinitely often, and let $i^*$ and $s^*$ be as in Lemma~\ref{lem:bounds}(2). Then every value of $z_{i^*}$ defined at a stage $\ge s^*$ is made undefined at a later $i^*$-stage.
\end{lemma}
\begin{proof}
Write $i=i^*$. After $s^*$, $i$ is never initialized. Suppose $z_i$ is defined in Step~2 of stage $s_0\ge s^*$ with value $z$ and is never made undefined. Let $s_0<s_1<\cdots$ be the stages at which $j_i$ receives the values $0,1,\ldots$, and let $(u_j,v_j)$ be the counts saved at $s_j$. We show by induction on $j$ that every $s_j$ is defined, and that $s_{j+1}$ is the least $i$-stage $t>s_j$ with $A_t>u_j$ or $C_t>v_j$; at this $t$ exactly one of the two inequalities holds, namely $A_t>u_j$ if $X(j)=0$ and $C_t>v_j$ if $X(j)=1$; and
\[
 (u_{j+1},v_{j+1})=\begin{cases}(u_j+q_j,v_j)&X(j)=0,\\ (u_j,v_j+q_j)&X(j)=1,\end{cases}\qquad q_j=4(t-s_j)-\begin{cases}2&j=0,\\0&j>0.\end{cases}
\]
By Lemma~\ref{lem:bounds}(2), $A_t\to h(a)$ and $C_t\to h(b)$ with $a=\infty$ or $b=\infty$, so $t$ exists. At the $i$-stages in $(s_j,t)$ neither inequality holds, so Step~1 does nothing, and Lemma~\ref{lem:held} applies to $s_j$ and $t$. If the inequality for the $(1-X(j))$-side held at $t$, Step~1 would make $z_i$ undefined. Hence only the inequality for the $X(j)$-side holds, Step~1 increases $j_i$ at $t$, so $s_{j+1}=t$, and by Lemma~\ref{lem:held}(3) the counts saved at $t$ are as displayed.

Consequently $X$ is computed by the following procedure, from the numbers $e$, $i$, $s_0$, $u_0$, $v_0$: for $j=0,1,\ldots$, find the least $i$-stage $t>s_j$ with $A_t>u_j$ or $C_t>v_j$; output $X(j)=0$ if $A_t>u_j$ and $X(j)=1$ otherwise; and compute $s_{j+1}=t$ and $(u_{j+1},v_{j+1})$ by the display. The schedule and the bounds are computable (Subsection~\ref{subsec:computable}), and the search for $t$ terminates for every $j$. So $X$ is computable, a contradiction.
\end{proof}


\begin{lemma}\label{lem:type}
Let $X$ be noncomputable. Then $M^X_e\cong M_e$.
\end{lemma}
\begin{proof}
\emph{Case 1: some candidate is visited infinitely often.} Let $i=i^*$, $s^*$, $y$, $a$, $b$ be as in Lemma~\ref{lem:bounds}(2). After $s^*$, $i$ is active and never initialized, its margins are fixed sets $P^L$ and $P^R$ (Lemma~\ref{lem:frozen}), and by Lemma~\ref{lem:form} the order at the end of every stage $s\ge s^*$ is $P^L,\lambda_i,\hat\mu_i,\rho_i,P^R$, where $\hat\mu_i$ is $\mu_i$ together with the lists of the active candidates $i'>i$; at the end of an $i$-stage $\hat\mu_i=\mu_i$.

(a) Step~2 is carried out at infinitely many $i$-stages. Indeed, at an $i$-stage at which $z_i$ is undefined after Step~1 it is carried out; and if $z_i$ is defined, it is made undefined at a later $i$-stage by Lemma~\ref{lem:decode}, and Step~2 follows at that stage.

(b) $\ell_i\to h(a)$ and $r_i\to h(b)$. By Lemmas~\ref{lem:frozen} and~\ref{lem:bounds}(2), $\ell_i$ is nondecreasing and $\ell_i\le A_s\le h(a)$. Let $m\in\omega$ with $m\le h(a)$. Then $A_s\ge m$ for all large $i$-stages $s$, and at each later $i$-stage at which Step~2 is carried out and $\ell_i<m$, $\ell_i$ increases. By (a), $\ell_i\ge m$ eventually. Likewise $r_i\to h(b)$.

(c) Every number of $M^X_e$ lies in $P^L\cup P^R$ or belongs to $\Gamma_i$ at the end of some stage $\ge s^*$. Let $x$ be a number not in $P^L\cup P^R$. Either $x$ exists at the end of stage $s^*$, or it is created later. In the first case $x$ is in $\Gamma_i$ at the end of stage $s^*$: the lists of the active candidates partition the order, $x$ is not in the margins, hence not in a list of a candidate $<i$, and Step~0 of the opening visit $s^*$ added to $\Gamma_i$ every list of an active candidate $>i$ (the numbers created at $s^*$ itself are inserted into $\Gamma_i$ in Steps~2 and~3). In the second case $x$ is created at a stage $s>s^*$, and it then belongs to the list of the visited candidate $i_s\ge i$, since new numbers enter only the list of the visited candidate; if $i_s>i$, then $x$ is added to $\Gamma_i$ in Step~0 at the next $i$-stage, and there is one, since $i$ is visited infinitely often.

(d) Every number that belongs to $\Gamma_i$ at the end of some stage $\ge s^*$ is eventually committed (to $\lambda_i$ or $\rho_i$, and then it stays there). Otherwise let $x$ be the least number belonging to $\Gamma_i$ at some stage $\ge s^*$ that is never committed; this includes numbers absorbed or inserted at $s^*$ itself. Every smaller number that belongs to $\Gamma_i$ at some stage $\ge s^*$ is eventually committed, and there are finitely many numbers smaller than $x$. By (a), there is an $i$-stage, after all of them are committed and after $x$ has entered $\Gamma_i$, at which Step~2 is carried out. At that moment $x\in\mu_i$, since $x$ is not committed; so $\mu_i$ is nonempty after the two new points are placed, and Step~2 chooses a new value of $z_i$. Every element of $\mu_i$ is a number belonging to $\Gamma_i$ and not committed, so the least element of $\mu_i$ as a number is $x$, and this is the value chosen. By Lemma~\ref{lem:decode}, $z_i=x$ is made undefined at a later $i$-stage, and this happens only in Step~1, which commits $z_i$. This contradicts the choice of $x$.

(e) From the start of the last run, once a point is in the left margin or committed left, no later insertion is made to its left; symmetrically for the right margin and points committed right. In detail, no number is ever inserted into $P^L\cup\lambda_i$ or to its left: at an $i$-stage new numbers are inserted at the left end of $\mu_i$ or to its right, and at a stage visiting $i'>i$ they are inserted in the slot of $i'$ between its outer margins (possibly at an end of $\Gamma_{i'}$, or in an empty slot), which lies strictly inside the gap of $i$. Points enter $\lambda_i$ only next to it: in Step~1, $z_i$ and the points of $\mu_i$ to its left form an initial segment of $\mu_i$, and in Step~2 the number $4s$ is at the left end of $\mu_i$. So $P^L\cup\bigcup_{s\ge s^*}\lambda_i[s]$ is an increasing union of finite initial segments of $M^X_e$, each an initial segment of the next, with $\ell_i[s]$ elements at stage $s$. By (b) it has order type $U(h(a))$. Symmetrically $\bigcup_{s\ge s^*}\rho_i[s]\cup P^R$ has order type $V(h(b))$. (The unions start at $s^*$: a point committed to one side in an earlier run of $i$ can lie in the opposite margin of the last run.) By (c) and (d) these two sets exhaust $M^X_e$, and the first precedes the second. Hence $M^X_e\cong U(h(a))+V(h(b))=M_e$.

\emph{Case 2: no candidate is visited infinitely often.} This case does not use that $X$ is noncomputable.

(a) Every number $x$ belongs, at every stage after its creation, to the list of exactly one active candidate (Lemma~\ref{lem:form}(1)), and it changes lists only in Step~0, to a smaller candidate. So $x$ eventually stays in the list of one candidate $i'$, its \emph{final candidate}. Let $\Gamma^\infty_{i'}$ be the set of numbers with final candidate $i'$.

(b) If $\Gamma^\infty_{i'}\ne\emptyset$, let $t_{i'}$ be the last $i'$-stage. Then $i'$ is not initialized after $t_{i'}$, since otherwise all numbers of $\Gamma_{i'}$ would move to a smaller candidate; and no number enters $\Gamma_{i'}$ after $t_{i'}$, as this happens only at $i'$-stages. So $\Gamma^\infty_{i'}$ is $\Gamma_{i'}$ at the end of stage $t_{i'}$; it is finite, and by Lemma~\ref{lem:form}(2) the gap of $i'$ set at $t_{i'}$ splits it into nonempty sets $\Gamma^{-,\infty}_{i'}$ and $\Gamma^{+,\infty}_{i'}$.

(c) If $i'<i''$ and $\Gamma^\infty_{i'},\Gamma^\infty_{i''}$ are nonempty, then $t_{i'}<t_{i''}$, and every element of $\Gamma^\infty_{i''}$ lies strictly between $g^-_{i'}$ and $g^+_{i'}$ (the gap set at $t_{i'}$). Indeed, if $t_{i''}<t_{i'}$, then $i''$ would be active at stage $t_{i'}$ and Step~0 would move $\Gamma_{i''}$ into $\Gamma_{i'}$, so $\Gamma^\infty_{i''}$ would be empty. The numbers in lists of candidates $>i'$ at stage $t_{i'}$ are moved into $\Gamma_{i'}$ at $t_{i'}$ and never return to a candidate $>i'$, so every element of $\Gamma^\infty_{i''}$ is created after $t_{i'}$. After $t_{i'}$, $i'$ is active with an unchanged gap, so by Lemma~\ref{lem:form} the lists of all candidates $>i'$ lie strictly inside that gap.

(d) Every list is finite, every number has a final candidate, and there are infinitely many numbers, so infinitely many final lists are nonempty; let $i_1<i_2<\cdots$ be their candidates. By (b) and (c),
\[
 M^X_e=\Gamma^{-,\infty}_{i_1}+\Gamma^{-,\infty}_{i_2}+\Gamma^{-,\infty}_{i_3}+\cdots+\cdots+\Gamma^{+,\infty}_{i_3}+\Gamma^{+,\infty}_{i_2}+\Gamma^{+,\infty}_{i_1},
\]
where every summand is a nonempty finite chain and every number lies in one summand by (a). The first part has type $\omega$ and the second type $\omega^*$, so $M^X_e\cong\omega+\omega^*=M_e$.
\end{proof}


For every $X$, $\Phi_0^X$ and $\Phi^X$ are total linear orders on $\NN$, computable from $X$ uniformly (Subsection~\ref{subsec:presentation}). Let $X$ be noncomputable. By Lemma~\ref{lem:type}, $\Phi_0^X\cong\sum_e(S_e+M_e)=L$, and $\Phi^X\cong\Phi_0^X$. The permutation $\pi_X$ is computable from $X$, so $\Phi^X\le_T X$; and $X(n)=1$ if and only if $2n$ precedes $2n+1$ in $\Phi^X$, so $X\le_T\Phi^X$. Hence $\Phi^X$ is a presentation of $L$ of degree $\deg_T(X)$. Every nonzero degree contains a noncomputable set, so $\Spec(L)$ contains every nonzero degree, and by Proposition~\ref{prop:no-computable} it does not contain $\mathbf 0$. By Lemma~\ref{lem:blocks}, $L$ is scattered, its finite condensation has type $\omega$, and it has Hausdorff rank $2$. 

This ends the proof of Theorem~\ref{thm:main}. \qed

\section{Trees, cuts and adjacent pairs}\label{sec:cuts}

A linear order is \emph{computable} if its domain is a computable set of natural numbers (finite strings and finitely many extra points being coded by numbers) and its order relation is computable; listing an infinite computable domain by increasing natural labels turns such an order into a computable presentation, without changing the degrees of its initial segments (the inverse is computable by search). A linear order $Q$ \emph{has endpoints} if it has a least point and a greatest point and these are distinct. A \emph{cut} of such an order is an initial segment of $Q$ that contains the least point and not the greatest. We identify a cut with its characteristic function on $Q$, and give the set of cuts the topology of pointwise convergence. For a linear order $Q$, let $\Adj(Q)$ be the set of adjacent pairs $(c,c')$ of $Q$, ordered by their first coordinates. A cut of the form $\{x:x\le c\}$, where $c$ has an immediate successor $c'$, is the cut \emph{of the adjacent pair} $(c,c')$. A string $\sigma\in T$ is a \emph{splitting node} of $T$ if $\sigma0\in T$ and $\sigma1\in T$; $\le_{\mathrm{lex}}$ denotes the lexicographic order of infinite binary sequences.

\begin{lemma}\label{lem:cuts}
Let $T$ be a nonempty computable binary tree without dead ends. Let $Q(T)$ consist of the splitting nodes of $T$, ordered by $\sigma<\tau$ if $\sigma10^\infty<_{\mathrm{lex}}\tau10^\infty$, together with a new least point and a new greatest point. (So the splitting nodes extending $\sigma0$ precede $\sigma$, those extending $\sigma1$ follow $\sigma$, and incompatible nodes are in lexicographic order; equivalently, the nodes are ordered by the midpoints of their dyadic intervals.)
\begin{enumerate}\tightlist
\item[(1)] $Q(T)$ is computable: its domain is a computable set and its order is computable.
\item[(2)] For $P\in[T]$ let $\operatorname{cut}(P)$ consist of the least point and the splitting nodes $\sigma$ with $\sigma10^\infty\le_{\mathrm{lex}}P$. Then $\operatorname{cut}$ is a bijection of $[T]$ onto the set of cuts of $Q(T)$; $P<_{\mathrm{lex}}P'$ if and only if $\operatorname{cut}(P)\subsetneq\operatorname{cut}(P')$; $P$ and $\operatorname{cut}(P)$ are computable from each other; and $\operatorname{cut}$ is a homeomorphism.
\item[(3)] A path $P$ is isolated if and only if $\operatorname{cut}(P)$ is the cut of an adjacent pair. Consequently $L(T)\cong\Adj(Q(T))$.
\item[(4)] If $T$ has only countably many paths, then $Q(T)$ is scattered.
\end{enumerate}
\end{lemma}
\begin{proof}
(1) The splitting nodes form a computable set, and two splitting nodes $\sigma,\tau$ are compared as follows: if $\sigma=\tau$ they are equal; otherwise let $m=\max(|\sigma|,|\tau|)$ and find the first difference of $\sigma10^\infty$ and $\tau10^\infty$ among their first $m+1$ bits. There is one: if the two sequences agreed on the bits $0,\ldots,m$, they would agree everywhere, as both are $0$ beyond position $m$, and then $\sigma=\tau$, since $|\sigma|$ is the position of the last $1$ in $\sigma10^\infty$. That this order has the stated description follows by comparing $\sigma10^\infty$ with $\tau10^\infty$ when $\tau$ extends $\sigma0$ or $\sigma1$.

(2) The set $\operatorname{cut}(P)$ contains the least point and not the greatest, and it is downward closed, since $\tau<\sigma$ and $\sigma10^\infty\le_{\mathrm{lex}}P$ give $\tau10^\infty<_{\mathrm{lex}}P$. For a splitting node $\sigma\subset P$ we have $\sigma\in\operatorname{cut}(P)$ if and only if $\sigma1\subset P$. Conversely, given a cut $C$, define a path $P_C$ by following the unique child in $T$ at a node of $P_C$ that is not splitting (it exists since $T$ has no dead ends), and at a splitting node $\rho\subset P_C$ taking $\rho1$ if $\rho\in C$ and $\rho0$ otherwise. Then $\operatorname{cut}(P_C)=C$. For splitting nodes on $P_C$ this is the remark above. If $\sigma$ is a splitting node not on $P_C$, let $\rho$ be the longest common initial segment of $\sigma$ and $P_C$; $\rho$ is a splitting node. If $\rho1\subset P_C$ and $\rho0\subseteq\sigma$, then $\sigma\in\operatorname{cut}(P_C)$, and $\sigma<\rho\in C$ gives $\sigma\in C$. If $\rho0\subset P_C$ and $\rho1\subseteq\sigma$, then $\sigma\notin\operatorname{cut}(P_C)$, and $\rho<\sigma$ with $\rho\notin C$ gives $\sigma\notin C$. Likewise $P_{\operatorname{cut}(P)}=P$. If $P<_{\mathrm{lex}}P'$ and $\rho$ is their longest common initial segment, then $\rho$ is a splitting node in $\operatorname{cut}(P')\setminus\operatorname{cut}(P)$; as both are initial segments, $\operatorname{cut}(P)\subseteq\{x:x<\rho\}\subseteq\operatorname{cut}(P')$. Membership of $\sigma$ in $\operatorname{cut}(P)$ depends only on the first $|\sigma|+1$ bits of $P$, and the first $n$ bits of $P_C$ depend only on the membership in $C$ of the splitting nodes of length $<n$. So the two are computable from each other, and $\operatorname{cut}$ is continuous with continuous inverse.

(3) If $(c,c')$ is an adjacent pair, the cuts containing $c$ and not $c'$ form an open set whose only member is $\{x:x\le c\}$; so this cut is an isolated point of the space of cuts. Conversely let $C$ be an isolated point. Then finitely many conditions of the form $x\in C$ or $x\notin C$ are satisfied by $C$ and by no other cut; add the conditions for the two endpoints. Let $c$ be the greatest point required to be in $C$ and $c'$ the least point required not to be; then $c<c'$. If $c<w<c'$, the cuts $\{x:x\le c\}$ and $\{x:x\le w\}$ both satisfy the conditions, which is impossible. So $c,c'$ are adjacent and $C=\{x:x\le c\}$. A path is isolated if and only if it is an isolated point of $[T]$, so by (2) the isolated paths correspond to the cuts of adjacent pairs; by (2) again the lexicographic order of paths corresponds to inclusion of cuts, and $\{x:x\le c\}\subseteq\{x:x\le d\}$ if and only if $c\le d$. This gives the isomorphism $L(T)\cong\Adj(Q(T))$.

(4) Suppose a copy $H$ of $\eta$ lies in $Q(T)$. For each initial segment $D$ of $H$ with $\emptyset\ne D\ne H$, the set $\{x\in Q(T):x\le d\text{ for some }d\in D\}$ is a cut of $Q(T)$ whose intersection with $H$ is $D$. There are $2^{\aleph_0}$ such $D$, hence $2^{\aleph_0}$ cuts and, by (2), $2^{\aleph_0}$ paths.
\end{proof}

\begin{lemma}\label{lem:treeofcuts}
Let $Q$ be a computable linear order with endpoints, and fix a computable listing $q_0,q_1,\ldots$, without repetitions, of its points other than the two endpoints (the listing is finite if $Q$ is finite). Let $T_Q$, the \emph{tree of cuts} of $Q$, be the set of binary strings $\tau$ for which some cut $C$ of $Q$ satisfies $\tau(n)=1\iff q_n\in C$ for every $n<|\tau|$ such that $q_n$ exists, and $\tau(n)=0$ for every other $n<|\tau|$. Then $T_Q$ is a computable binary tree without dead ends. Its paths are exactly the sequences $P_C$ with $P_C(n)=1\iff q_n\in C$ (and $P_C(n)=0$ if $q_n$ does not exist), for the cuts $C$ of $Q$. For cuts $C,C'$, $P_C<_{\mathrm{lex}}P_{C'}$ if and only if $C\subsetneq C'$; $P_C$ and $C$ are computable from each other; and $P_C$ is isolated if and only if $C$ is the cut of an adjacent pair. Consequently $L(T_Q)\cong\Adj(Q)$. If $Q$ has only countably many cuts, $T_Q$ has only countably many paths.
\end{lemma}
\begin{proof}
A string $\tau$ satisfying the padding condition belongs to $T_Q$ if and only if every point $q_n$ with $\tau(n)=1$ lies below every point $q_m$ with $\tau(m)=0$: in that case the set of points below or equal to the greatest point $q_n$ with $\tau(n)=1$ (or the set containing only the least point, if there is no such $n$) is a suitable cut. This test is finite, so $T_Q$ is computable. If a cut $C$ witnesses $\tau\in T_Q$, it also witnesses that the extension of $\tau$ by its decision at the next index belongs to $T_Q$; so there are no dead ends. If $P$ is a path, the set consisting of the least point and the $q_n$ with $P(n)=1$ is downward closed, since the finite tests for longer and longer initial segments of $P$ succeed; so it is a cut $C$ with $P=P_C$. Conversely each $P_C$ is a path. If $n$ is the first index where $P_C$ and $P_{C'}$ differ and $P_{C'}(n)=1$, then $q_n\in C'\setminus C$, so $C\subsetneq C'$. The two descriptions are computable from each other by definition, and the topology of $[T_Q]$ is the topology of the characteristic functions of cuts; so the argument of Lemma~\ref{lem:cuts}(3) applies.
\end{proof}

\begin{lemma}\label{lem:adj-blocks}
Let $Q$ be a scattered linear order.
\begin{enumerate}\tightlist
\item[(1)] Every block of $Q$ is finite or of order type $\omega$, $\omega^*$ or $\zeta$.
\item[(2)] Every infinite convex subset of $Q$ contains infinitely many adjacent pairs.
\item[(3)] The blocks of $\Adj(Q)$ are the sets of adjacent pairs that lie in a single block of $Q$ with at least two points. A finite block of $m\ge2$ points gives a block of $m-1$ pairs, and an infinite block gives a block of the same order type. A block with one point gives no pairs.
\end{enumerate}
\end{lemma}
\begin{proof}
(1) For a fixed point $x$ of a block, map $y$ to the number of points in $[x,y)$ if $x\le y$, and to minus the number of points in $[y,x)$ if $y<x$. This embeds the block into the integers as an interval.

(2) Let $J$ be an infinite convex subset with only finitely many adjacent pairs, and remove their points from $J$. The remaining set splits into finitely many convex subsets of $Q$, one of which, $J'$, is infinite. Two points of $J'$ are not adjacent, since they would form one of the removed pairs; so by convexity some point of $J'$ lies between them. Thus $J'$ is an infinite dense order, and it contains a copy of $\eta$, contrary to scatteredness.

(3) The two points of an adjacent pair lie in one block. By (1), within a block with at least two points the adjacent pairs are the pairs $(y,y')$ with $y'$ the immediate successor of $y$; ordered by first coordinates they form a consecutive chain of $m-1$ pairs if the block has $m$ points, and an order of the type of the block if it is infinite. If $(c,c')$ and $(w,w')$ are pairs in different blocks with $c<w$, then $[c',w]$ is infinite and convex, so by (2) it contains infinitely many adjacent pairs, and their first coordinates lie strictly between $c$ and $w$. So pairs from different blocks of $Q$ are at infinite distance in $\Adj(Q)$.
\end{proof}

\begin{lemma}\label{lem:singletons}
Let $Q$ be a scattered linear order. Call a block with exactly one point a \emph{singleton block}.
\begin{enumerate}\tightlist
\item[(1)] Between any two singleton blocks of $Q$ there is a block with at least two points.
\item[(2)] Let $\{s\}$ be a singleton block and $B$ a block with at least two points such that no block with at least two points lies strictly between them. If $s<B$, then $B$ has no least point; if $B<s$, then $B$ has no greatest point.
\end{enumerate}
\end{lemma}
\begin{proof}
(1) Let $\{s\}$ and $\{s'\}$ be singleton blocks with $s<s'$. The interval $(s,s')$ is infinite, since otherwise $s$ and $s'$ would be at finite distance. By Lemma~\ref{lem:adj-blocks}(2) it contains an adjacent pair, whose block has at least two points and lies strictly between $\{s\}$ and $\{s'\}$.

(2) Suppose $s<B$ and $B$ has a least point $b$. A point strictly between $s$ and $b$ would lie in a block strictly between $\{s\}$ and $B$, hence in a singleton block, and by (1) there would be a block with at least two points between it and $\{s\}$, contrary to the hypothesis. So $s$ and $b$ are adjacent and lie in one block, which is impossible. The case $B<s$ is symmetric.
\end{proof}

\section{An obstruction to PAC trees}\label{sec:pac}

We use the pairs $(a_e,b_e)$ of Subsection~\ref{subsec:computable}, including $(a_e,b_e)=(\infty,\infty)$ for $e\in Z$. For $r\in\{0,1,2\}$, an order \emph{of form $\cP_r$} is an order
\begin{equation}\label{eq:forms}
\begin{gathered}
 (2+r)+\sum_{e\in\omega}\bigl(\zeta+(k_e+r)+\zeta+D^r_e+\delta_e+E^r_e\bigr)+\tau,\\
 D^r_e=(2+r)+U(h(a_e)),\qquad E^r_e=V(h(b_e))+(2+r),
\end{gathered}
\end{equation}
where $\delta_e$ and $\tau$ are natural numbers at most $r$, and $\delta_e=0$ unless $a_e=b_e=\infty$. We call $\tau$ the \emph{terminal length}. These local terms are used only in this section and the next. By~\eqref{eq:blocks}, $L$ has form $\cP_0$ (with all $\delta_e=0$ and $\tau=0$).

\begin{lemma}\label{lem:form-blocks}
The blocks of an order of form $\cP_r$ are its nonempty displayed summands in~\eqref{eq:forms}. Its finite blocks are: the leading block, with $2+r$ points; the central blocks, with $k_e+r$ points; the blocks $D^r_e$ with $a_e<\infty$ and $E^r_e$ with $b_e<\infty$, with $2+r+h(a_e)$ and $h(b_e)+2+r$ points; the middle blocks, with $\delta_e>0$ points; and the terminal block, with $\tau>0$ points. Such an order is scattered, its finite condensation has type $\omega$ if $\tau=0$ and $\omega+1$ if $\tau>0$, and it has Hausdorff rank $2$.
\end{lemma}
\begin{proof}
As in the proof of Lemma~\ref{lem:blocks}, every closed interval inside a summand is finite, and at each division between consecutive nonempty summands one side lacks the facing endpoint; where $\delta_e>0$ we have $a_e=b_e=\infty$, so $D^r_e$ has no last point and $E^r_e$ no first point. No adjacent pair joins a point of the terminal block to a point of the rows, since infinitely many rows lie between them. The remaining assertions follow as in Lemma~\ref{lem:blocks}; the finite condensation $\omega+1$ has two blocks, so the rank is again $2$.
\end{proof}

\begin{lemma}\label{lem:forms}
Let $Q$ be a scattered linear order with endpoints, and let $r\in\{0,1\}$. If $\Adj(Q)$ has form $\cP_r$, with numbers $\delta_e$ and $\tau$, then $Q$ has form $\cP_{r+1}$, with the same pairs $(a_e,b_e)$, with middle lengths $\delta'_e=\delta_e+1$ if $\delta_e>0$ and $\delta'_e\in\{0,1\}$ if $\delta_e=0$, and with terminal length $\tau'=\tau+1$ if $\tau>0$ and $\tau'=1$ if $\tau=0$. In particular $\tau'>0$.
\end{lemma}
\begin{proof}
By Lemma~\ref{lem:adj-blocks}(3), the blocks of $Q$ with at least two points correspond, in order, to the blocks of $\Adj(Q)$, each finite one with one more point and each infinite one of the same type. By Lemma~\ref{lem:form-blocks} applied to $\Adj(Q)$, these blocks of $Q$ are, in order: the leading block with $3+r$ points; for each $e$, a copy of $\zeta$, the central block with $k_e+r+1$ points, a copy of $\zeta$, the block $D^{r+1}_e$, a block with $\delta_e+1$ points if $\delta_e>0$, and the block $E^{r+1}_e$; and, if $\tau>0$, a block with $\tau+1$ points. (If $a_e=\infty$, the block of type $(2+r)+\omega$ becomes one of type $\omega\cong(3+r)+\omega$.)

It remains to find the singleton blocks of $Q$, using Lemma~\ref{lem:singletons}. None lies before the leading block, which has a least point. Between two consecutive blocks of the list, a singleton block requires that the left one has no greatest point and the right one no least point, and then there is at most one. The only consecutive pairs of the list with this property are $D^{r+1}_e,E^{r+1}_e$ with $\delta_e=0$ and $a_e=b_e=\infty$, where we get $\delta'_e\in\{0,1\}$; in every other consecutive pair, the left block has a greatest point or the right block has a least point. If $\tau>0$, no singleton block lies between the rows and the block with $\tau+1$ points, since that block has a least point and no block with at least two points lies between, and none lies after it, since it has a greatest point; so $\tau'=\tau+1$. If $\tau=0$, the blocks of the list have no last one, so the greatest point of $Q$ forms a singleton block after all of them, and by Lemma~\ref{lem:singletons}(1) it is the only one there; so $\tau'=1$. Now $\delta'_e,\tau'\le r+1$, and $\delta'_e>0$ only if $a_e=b_e=\infty$, so $Q$ has form $\cP_{r+1}$.
\end{proof}

\subsection{Diagonalization against choices of direction}

\begin{definition}
A relation $\Psi\subseteq\NN\times\{\uparrow,\downarrow\}$ is \emph{sound} if $(e,\uparrow)\in\Psi$ implies $a_e=\infty$ and $(e,\downarrow)\in\Psi$ implies $b_e=\infty$. Let $\operatorname{dom}(\Psi)=\{e:(e,\uparrow)\in\Psi\text{ or }(e,\downarrow)\in\Psi\}$.
\end{definition}

\begin{lemma}\label{lem:directions}
For every sound $\Sigma^0_3$ relation $\Psi$, the set $Z\setminus\operatorname{dom}(\Psi)$ is $\Pi^0_3$ and not $\Sigma^0_3$. In particular it is infinite.
\end{lemma}
\begin{proof}
\emph{Witnesses.} Since $\Psi$ is $\Sigma^0_3$, there is a computable relation $R_\Psi$ such that $(g,c)\in\Psi$ if and only if $\exists m\,\forall n\,\exists s\,R_\Psi(g,c,m,n,s)$. List the pairs $(m,c)$ with $c\in\{\uparrow,\downarrow\}$ computably and without repetitions as $\kappa=0,1,2,\ldots$; we call $\kappa$ a \emph{witness} (these are not the candidates of Subsection~\ref{subsec:computable}, and the numbers $m$ are not the numbers $a_e$ of the intervals), write $(m_\kappa,c_\kappa)$ for the $\kappa$-th pair, and say that $\kappa$ \emph{succeeds at $g$} if $\forall n\,\exists s\,R_\Psi(g,c_\kappa,m_\kappa,n,s)$. Then $g\in\operatorname{dom}(\Psi)$ if and only if some $\kappa$ succeeds at $g$, and $(g,c_\kappa)\in\Psi$ for every $\kappa$ that succeeds at $g$.

\emph{A unique code.} Fix a computable injective coding of the finite sequences of natural numbers by natural numbers, with a computable set of codes. For a code $w$ of a finite sequence $(\kappa,n_0,\ldots,n_{\kappa-1})$, let $P(g,w)$ say that $\kappa$ succeeds at $g$ and, for every $l<\kappa$, $\forall s\,\neg R_\Psi(g,c_l,m_l,n_l,s)$ and $\forall n<n_l\,\exists s\,R_\Psi(g,c_l,m_l,n,s)$; let $P(g,w)$ be false for other $w$. Then $P$ is uniformly $\Pi^0_2$. If some witness succeeds at $g$, then $P(g,w)$ holds for exactly one $w$, which codes the least successful $\kappa$ together with the least failing argument $n_l$ of each $l<\kappa$; otherwise $P(g,w)$ holds for no $w$. Let $c(w)=c_\kappa$ for every code $w$ of a nonempty sequence whose first entry is $\kappa$, whether or not $P(g,w)$ holds, and $c(w)={\uparrow}$ in every other case (including the code of the empty sequence and numbers that are not codes); such malformed $w$ fail $P$. So the direction $c(w)$ is read from the syntax of $w$ alone, and the construction of $\Lambda$ below uses only this syntax and the computable relation $R'$; it makes no query about the truth of $P$. (Which blocks of $\Lambda$ end up finite does depend on that truth.) Write $P(g,w)\iff\forall n\,\exists s\,R'(g,w,n,s)$ with $R'$ computable, and let $\chi_{g,w}$ be a chain with one point for each $s$ at which the greatest $m\le s$ with $\forall n<m\,\exists s'\le s\,R'(g,w,n,s')$ increases; $\chi_{g,w}$ is finite if $P(g,w)$ fails and of type $\omega$ if it holds. Let $O_w=\omega$ if $c(w)={\uparrow}$ and $O_w=\omega^*$ if $c(w)={\downarrow}$.

\emph{The order $\Lambda$.} Let
\[
\begin{gathered}
 \Lambda=\sum_{g\in\omega^*}\sum_{w\in\omega}\Lambda_{g,w},\\
 \Lambda_{g,w}=(\omega^*+\chi_{g,w})+k_g+\zeta+2+O_w+2+(\omega^*+\chi_{g,w})+k_{g+1}+\zeta .
\end{gathered}
\]
We call $\Lambda_{g,w}$ the \emph{column} $(g,w)$, and its two summands $2$ next to $O_w$ its \emph{caps}; the columns with first index $g$ form \emph{group} $g$, and the groups appear in decreasing order of $g$. $\Lambda$ has a computable presentation: use a computable partition of $\NN$ into infinite parts, one for each column, compare points of different columns by the order of the columns, and build each column as an increasing union of finite orders: at stage $0$ put in its finite pieces (the two central chains and the two caps), and at each stage add a new point to each infinite piece other than the two copies of $\chi_{g,w}$, and a new last point to both copies of $\chi_{g,w}$ whenever the chain receives one, the points of one stage being added in a fixed order, each in its intended position. The $n$-th element of the part of a column names the $n$-th point that appears in that column; since every column receives new points at every stage, finding it never waits for the truth of $P$. Comparisons between existing points never change.

\emph{Blocks of $\Lambda$.} If $P(g,w)$ fails, each $\omega^*+\chi_{g,w}$ has a greatest point, adjacent to the first point of the following central chain, so both central chains of the column lie in infinite blocks. If $P(g,w)$ holds, each $\omega^*+\chi_{g,w}$ has type $\zeta$ and both central chains $k_g$ and $k_{g+1}$ of the column are blocks. In either case the only other finite block of the column is one of its two-point caps: if $O_w=\omega$, the cap before $O_w$ lies in the block of $O_w$ and the cap after $O_w$ is a block; if $O_w=\omega^*$, the cap before is a block and the cap after lies in the block of $O_w$. No adjacent pair joins two columns, since each column begins with $\omega^*$, which has no least point. So the finite blocks of $\Lambda$ with an odd number of points are exactly the central chains of the columns $(g,w)$ for which $P(g,w)$ holds.

\emph{The $e$-tuples of $\Lambda$.} Since $\Lambda$ is computable, it equals $(\NN,<_e)$ for some $e$ with $B_e$ total; fix such an $e$. Let $i$ be an $e$-tuple of $\Lambda$. By the remark in Subsection~\ref{subsec:notation}, its chains $x_1<\cdots<x_{k_e}$ and $x'_1<\cdots<x'_{k_{e+1}}$ are blocks with $k_e$ and $k_{e+1}$ points, hence central chains of columns for which $P$ holds. Blocks with $k_e$ points are first central chains of columns in group $e$ or second central chains of columns in group $e-1$ (for $e=0$ there is no group $-1$); blocks with $k_{e+1}$ points are second central chains in group $e$ or first central chains in group $e+1$. As groups appear in decreasing order of $g$ and the first chain precedes the second, both chains belong to group $e$. Group $e$ has at most one column $(e,w)$ with $P(e,w)$, so both chains lie in that column, between them the order is $\zeta+2+O_w+2+\zeta$, and the analysis of the proof of Lemma~\ref{lem:separators} applies: if $O_w=\omega$, the points with $F$ are the first points of the two caps and the only point with $G$ is the last point of the second cap; symmetrically, if $O_w=\omega^*$, the only point with $F$ is the first point of the first cap and the points with $G$ are the last points of the two caps; condition (iii) of Definition~\ref{def:tuple} restricts $d_1$ and $f_2$ to these points, and then conditions (i) and (ii) force $d_1,d_2$ to be the cap before $O_w$ and $f_1,f_2$ the cap after it, with $I(i)=O_w$. Conversely these points form an $e$-tuple. So $\Lambda$ has exactly one $e$-tuple, with interval $O_w$, if some witness succeeds at $e$, and no $e$-tuple otherwise.

\emph{Conclusion.} Suppose some witness succeeds at $e$, and let $w$ be the code with $P(e,w)$. By the previous paragraph and Subsection~\ref{subsec:computable}, $\Theta_e$ holds for exactly one candidate, the $e$-tuple of $\Lambda$, which is therefore visited infinitely often, and $(a_e,b_e)$ consists of the numbers of points of $O_w$ below and above the point $y$ chosen there. If $c(w)={\uparrow}$, then $O_w=\omega$ and $a_e<\infty$, although $(e,\uparrow)\in\Psi$; if $c(w)={\downarrow}$, then $O_w=\omega^*$ and $b_e<\infty$, although $(e,\downarrow)\in\Psi$. Either way $\Psi$ is not sound. Hence no witness succeeds at $e$, so $e\notin\operatorname{dom}(\Psi)$, and $\Lambda$ has no $e$-tuple, so $\Theta_e$ fails for every candidate and $e\in Z$.

Thus $Z\setminus\operatorname{dom}(\Psi)$ is nonempty for every sound $\Sigma^0_3$ relation $\Psi$. It is $\Pi^0_3$, since $Z$ is $\Pi^0_3$ (Subsection~\ref{subsec:computable}) and $\operatorname{dom}(\Psi)$ is $\Sigma^0_3$. If it were $\Sigma^0_3$, then $\Psi'=\Psi\cup\{(e,\uparrow):e\in Z\setminus\operatorname{dom}(\Psi)\}$ would be a sound $\Sigma^0_3$ relation, since $a_e=b_e=\infty$ for $e\in Z$, with $Z\subseteq\operatorname{dom}(\Psi')$; this contradicts the first part applied to $\Psi'$. Every finite set is $\Sigma^0_3$, so $Z\setminus\operatorname{dom}(\Psi)$ is infinite.
\end{proof}

\subsection{Reading directions from a presentation}

Let $Q$ be a linear order and $r\in\{1,2\}$. An \emph{$(e,r)$-tuple} in $Q$ is a sequence of four chains $\bar x<\bar u<\bar v<\bar x'$, each consecutive, with $k_e+r$, $2+r$, $2+r$ and $k_{e+1}+r$ points, such that $F$ holds at the first points of $\bar x$, $\bar x'$ and $\bar u$, $G$ holds at the last points of $\bar x$, $\bar x'$ and $\bar v$, and the open interval $J$ from the last point of $\bar u$ to the first point of $\bar v$ is infinite. For a computable $Q$, the condition that a given sequence of points is an $(e,r)$-tuple is uniformly $\Pi^0_2$, by the argument of Subsection~\ref{subsec:computable}.

\begin{proposition}\label{prop:noncompcuts}
Let $r\in\{1,2\}$ and let $Q$ be a computable linear order of form $\cP_r$ with terminal length $\tau>0$. Then every cut of $Q$ is computable in $0'$, infinitely many cuts of $Q$ are not computable, and every noncomputable cut of $Q$ is the limit, from below and from above, of cuts of adjacent pairs.
\end{proposition}
\begin{proof}
\emph{The $(e,r)$-tuple.} Let $\bar x<\bar u<\bar v<\bar x'$ be an $(e,r)$-tuple in $Q$. By the remark in Subsection~\ref{subsec:notation}, $\bar x$ and $\bar x'$ are blocks with $k_e+r$ and $k_{e+1}+r$ points, numbers of the parity of $r+1$. By Lemma~\ref{lem:form-blocks}, the leading block and the finite blocks $D^r_{e'}$, $E^r_{e'}$ have the parity of $r$, and the middle and terminal blocks have at most $r<k_e+r$ points. So $\bar x$ and $\bar x'$ are the central blocks of row $e$ and row $e+1$, and between them $Q$ is $\zeta+D^r_e+\delta_e+E^r_e+\zeta$. The first point of $\bar u$ satisfies $F$, so it is the first point of $D^r_e$, the first point of the middle block (if $\delta_e>0$), or the first point of $E^r_e$ (if $b_e<\infty$). A consecutive chain of $2+r$ points cannot start at the first point of the middle block, which has at most $r$ points and is followed by $E^r_e$ without a first point. Dually, $\bar v$ ends at the last point of $E^r_e$ or, if $a_e<\infty$, at the last point of $D^r_e$. As in the proof of Lemma~\ref{lem:separators}, the infinitude of $J$ and $\bar u<\bar v$ leave only one choice: $\bar u$ consists of the first $2+r$ points of $D^r_e$ and $\bar v$ of the last $2+r$ points of $E^r_e$. These exist also when $h(a_e)=0$ or $h(b_e)=0$, and they form an $(e,r)$-tuple. So $Q$ has exactly one $(e,r)$-tuple, and
\[
 J\cong U(h(a_e))+\delta_e+V(h(b_e)).
\]

\emph{A sound relation.} Let $(e,\uparrow)\in\Psi_Q$ if there are an $(e,r)$-tuple of $Q$ and an index of a total computable function enumerating a strictly increasing infinite sequence of points of its interval $J$; define $(e,\downarrow)\in\Psi_Q$ with ``decreasing'' in place of ``increasing''. Guessing the tuple and the index, and checking the tuple and, for every $n$, the convergence of the first $n$ values in the required order inside $J$, gives a $\Sigma^0_3$ definition. $\Psi_Q$ is sound: if $a_e<\infty$ then $b_e=\infty$, $\delta_e=0$ and $J\cong h(a_e)+\omega^*$, which has no infinite increasing sequence; dually for $b_e<\infty$.

\emph{Noncomputable cuts.} If $a_e=\infty$ and the cut $C$ consisting of all points up to the end of $D^r_e$ is computable, then $C\cap J$ is a computable copy of $\omega$, and searching in it for larger and larger points gives an increasing sequence in $J$, so $(e,\uparrow)\in\Psi_Q$. Dually, if $b_e=\infty$ and the cut consisting of all points before the start of $E^r_e$ is computable, then $(e,\downarrow)\in\Psi_Q$. (The programs may use the tuple and the index of the cut as constants.) By Lemma~\ref{lem:directions}, infinitely many $e\in Z$ satisfy $e\notin\operatorname{dom}(\Psi_Q)$; for these $a_e=b_e=\infty$. For such $e$, if $\delta_e>0$ the cut up to the end of $D^r_e$ would be computable by comparison with the first point of the middle block; so $\delta_e=0$, and the single cut between $D^r_e$ and $E^r_e$ is not computable. Different $e$ give different cuts.

\emph{Every cut is computable in $0'$.} A cut with a greatest point or with a least point outside it is computable from that point. Every other cut $C$ is a union of blocks, since a cut that divides a block has a greatest point; at its boundary, the block just before it (if $C$ has a last block) has no greatest point, and the block just after it (if there is a first block outside $C$) has no least point. By Lemma~\ref{lem:form-blocks}, the only such boundaries are those between $D^r_e$ and $E^r_e$ with $\delta_e=0$ and $a_e=b_e=\infty$: every other boundary has a finite block, or a block with the facing endpoint, on one side. This includes the boundary between the rows and the terminal block, which has a least point because $\tau>0$. Let $d$ be the first point of $D^r_e$ and $f$ the last point of $E^r_e$; these two points are fixed for the given cut and are used as constants (the argument treats one cut at a time and does not list the noncomputable cuts uniformly). For a point $x$, decide $x<d$ or $x>f$ by comparison. If $d\le x\le f$, use $0'$ to search for a finite consecutive chain from $d$ to $x$ or from $x$ to $f$ (with no edges, that is, the single point $x$, if $x=d$ or $x=f$): adjacency is a $\Pi^0_1$ relation in the computable order $Q$, so $0'$ decides it, and exactly one search succeeds, according as $x\in D^r_e$ or $x\in E^r_e$. So $C$ is computable in $0'$. Finally, at such a boundary the adjacent pairs of $D^r_e\cong\omega$ are cofinal below $C$ and those of $E^r_e\cong\omega^*$ are coinitial above it, so their cuts converge to $C$ from below and from above.
\end{proof}

\begin{corollary}
Let $T$ be a computable binary tree without dead ends and with only countably many paths such that $L(T)\cong L$. Then the nonisolated paths of $T$ have order type $\omega+1$ in the lexicographic order. The second Cantor--Bendixson derivative of $[T]$ has one point and the third is empty.
\end{corollary}
\begin{proof}
The Cantor--Bendixson derivative of a space is the subspace of its nonisolated points. By Lemma~\ref{lem:cuts}, $Q(T)$ is scattered, $\Adj(Q(T))\cong L$ has form $\cP_0$ with $\tau=0$, and by Lemma~\ref{lem:forms}, $Q(T)$ has form $\cP_1$ with terminal length $1$. By Lemma~\ref{lem:cuts}(2)--(3), the nonisolated paths correspond to the cuts that are not cuts of adjacent pairs. A cut that divides a block is the cut of an adjacent pair, so these are the cuts at the boundaries of blocks. By Lemma~\ref{lem:form-blocks} the blocks of $Q(T)$ have order type $\omega+1$, so the boundaries form an order of type $\omega+1$: one between any two consecutive blocks, and one just before the last point. Each boundary between consecutive blocks $B<B'$ is isolated among the boundary cuts, since it is the only one containing a given point of $B$ and not a given point of $B'$. The last boundary is the limit of the others, since any finitely many membership conditions satisfied by it are satisfied by all sufficiently late boundaries. This gives the derivatives.
\end{proof}

\section{A computable order with no PAC representation}\label{sec:K}

Let $Y\in 2^\omega$ be the computable sequence $Y(j)=j\bmod 2$, and let $M^Y_e$ be the order built in Subsection~\ref{subsec:oracle} with $X=Y$; the schedule and the bounds are those of Subsection~\ref{subsec:computable}. Lemma~\ref{lem:decode} does not apply to $Y$, so a value of $z$ may stay uncommitted forever.

\begin{lemma}\label{lem:alternating}
For every $e$,
\[
 M^Y_e\cong U(h(a_e))+\delta_e+V(h(b_e))\qquad\text{for some }\delta_e\in\{0,1\},
\]
and $\delta_e=1$ only if $a_e=b_e=\infty$.
\end{lemma}
\begin{proof}
If no candidate is visited infinitely often, Case~2 of the proof of Lemma~\ref{lem:type}, which does not use that $X$ is noncomputable, gives $M^Y_e\cong\omega+\omega^*$; so $\delta_e=0$. Suppose some candidate is visited infinitely often, and let $i=i^*$, $s^*$, $a$, $b$ be as in Lemma~\ref{lem:bounds}(2). If every value of $z_i$ defined at a stage $\ge s^*$ is made undefined at a later $i$-stage, Case~1 of the proof of Lemma~\ref{lem:type}, with this fact in place of Lemma~\ref{lem:decode}, gives $M^Y_e\cong U(h(a))+V(h(b))$; so $\delta_e=0$.

Otherwise let $z$ be a value of $z_i$ defined at a stage $s_0\ge s^*$ and never made undefined. The first paragraph of the proof of Lemma~\ref{lem:decode} does not use that $X$ is noncomputable; with $X=Y$ it shows that the rounds $j=0,1,\ldots$ of $z$ start at stages $s_0<s_1<\cdots$, that at $s_{j+1}$ only the bound on the $Y(j)$-side exceeds its saved count, and that $u_{j+1}=u_j+q_j$ if $Y(j)=0$ and $v_{j+1}=v_j+q_j$ if $Y(j)=1$, with $q_j\ge2$. Since $Y(j)$ alternates, $u_j\to\infty$ and $v_j\to\infty$. At $s_{j+1}$ for even $j$ we have $A_{s_{j+1}}>u_j$, so the bounds $A_s$ are unbounded, and $h(a)=\infty$, that is, $a=\infty$; likewise $b=\infty$.

After $s_0$, $z_i=z$ stays defined, so Step~2 is never carried out again at an $i$-stage and Step~1 commits nothing; $\lambda_i$ and $\rho_i$ no longer change. At each $i$-stage $t\ge s_0$, Step~3 inserts a block $\nu_t$ of consecutive points immediately on the $Y(j_i)$-side of $z$ and sets the gap of $i$ between the first two of these points. Let $G_t$ consist of $\nu_t$ and the points inserted at the stages strictly between $t$ and the next $i$-stage. By Lemma~\ref{lem:form}, those points lie in the gap set at $t$ (until the next $i$-stage they belong to lists of active candidates $>i$, not to $\mu_i$; Step~0 of that stage adds them to $\Gamma_i$), so $G_t$ is an interval of $M^Y_e$; and $G_t$ lies on the $Y(j_i)$-side of $z$, closer to $z$ than every point that was strictly on that side of $z$ before Step~3 of stage $t$. (For $t=s_0$ these are the points present immediately after Step~2 that lie strictly on that side of $z$; $z$ lies between the two points inserted in Step~2 or is one of them, so at most one of these two points is among them.) Once $G_t$ is complete, that is, from the next $i$-stage on, every point inserted on that side of $z$ is placed nearer to $z$ than $G_t$, so no later insertion divides $G_t$. So the sets $G_t$ on the left of $z$ occur, from left to right, in increasing order of $t$, and those on the right of $z$ in decreasing order of $t$. Each round has at least one $i$-stage, so there are infinitely many sets $G_t$ on each side, each finite and nonempty. Every point inserted after Step~2 of stage $s_0$ lies in exactly one $G_t$, and only finitely many points were present before. Hence $M^Y_e\cong\omega+1+\omega^*=U(\infty)+1+V(\infty)$, with $z$ as the middle point; so $\delta_e=1$ and $a_e=b_e=\infty$.
\end{proof}

\emph{Remark.} Infinitely many $e$ have $\delta_e=1$, that is, a value of $z_{i^*}$ that is never made undefined. Otherwise there is $e_0$ with $\delta_e=0$ for all $e\ge e_0$. For the finitely many $e<e_0$ with $\delta_e=1$ we have $a_e=b_e=\infty$, so $M_e=\omega+\omega^*$; replacing $M^Y_e$ by a computable copy of $\omega+\omega^*$ for these $e$, and keeping the uniformly computable orders $M^Y_e$, which are isomorphic to $M_e$, for all other $e$, gives a computable presentation of $\sum_e(S_e+M_e)=L$, contrary to Proposition~\ref{prop:no-computable}. This fact is not used below.

Let
\[
 K=(2+1)+\sum_{e\in\omega}\bigl(\zeta+(k_e+1)+\zeta+(2+1)+M^Y_e+(2+1)\bigr).
\]
$K$ has a computable presentation, obtained as in Subsection~\ref{subsec:presentation} from the uniformly computable orders $M^Y_e$ (without the permutation $\pi_X$). By Lemma~\ref{lem:alternating}, $(2+1)+M^Y_e+(2+1)=D^1_e+\delta_e+E^1_e$, so $K$ has form $\cP_1$ with terminal length $0$, and $K+1$ has form $\cP_1$ with terminal length $1$. By Lemma~\ref{lem:form-blocks}, $K$ is scattered of Hausdorff rank $2$.

\begin{proof}[Proof of Theorem~\ref{thm:pac}]
(1) $K+1$ is a computable order with endpoints. By Lemma~\ref{lem:treeofcuts}, its tree of cuts $T_{K+1}$ is a computable binary tree without dead ends with $L(T_{K+1})\cong\Adj(K+1)$. By Lemma~\ref{lem:adj-blocks}(3), passing from $K+1$ to $\Adj(K+1)$ removes one point from the leading block, from each central block and from each finite $D^1_e$ and $E^1_e$, keeps the infinite blocks, and deletes the singleton blocks (the middle blocks with $\delta_e=1$ and the terminal block). The result has the blocks of $L$ in~\eqref{eq:blocks}, in the same order, so $\Adj(K+1)\cong L$. A cut of $K+1$ either divides a block, and then it is $\{x:x\le c\}$ for some point $c$, or it is a union of blocks forming an initial segment of the block order $\omega+1$; so $K+1$ has only countably many cuts, and $T_{K+1}$ has only countably many paths.

(2) Let $T$ be as in~(2). Since $L(T)\cong L$ is nonempty, $T$ is nonempty. By Lemma~\ref{lem:cuts}, $Q(T)$ is a computable scattered order with endpoints and $\Adj(Q(T))\cong L$, which has form $\cP_0$ with terminal length $0$. By Lemma~\ref{lem:forms}, $Q(T)$ has form $\cP_1$ with terminal length $1$. By Proposition~\ref{prop:noncompcuts} with $r=1$, every cut of $Q(T)$ is computable in $0'$, infinitely many cuts are not computable, and every noncomputable cut is the limit from below and from above of cuts of adjacent pairs. By Lemma~\ref{lem:cuts}(2)--(3), the correspondence between paths and cuts preserves Turing degree, order and the topology, and sends isolated paths to cuts of adjacent pairs; so the paths of $T$ have the three stated properties. A PAC tree has only computable paths, and hence only countably many paths, so it does not represent $L$.

(3) The order $K$ is computable, scattered and of Hausdorff rank $2$. Suppose $K$ or $K+1$ is isomorphic to $L(T)$ for a PAC tree $T$. Then $T$ is nonempty and has only countably many paths, all computable. By Lemma~\ref{lem:cuts}, $Q(T)$ is a computable scattered order with endpoints, all of whose cuts are computable, and $\Adj(Q(T))\cong K$ or $K+1$, which has form $\cP_1$. By Lemma~\ref{lem:forms} with $r=1$, $Q(T)$ has form $\cP_2$ with positive terminal length, and by Proposition~\ref{prop:noncompcuts} with $r=2$ it has a noncomputable cut. This contradiction proves the first assertion of~(3); the second is~(1).
\end{proof}

\begin{corollary}
Every nonempty linear order of Hausdorff rank at most $1$ is isomorphic to $L(T)$ for some PAC tree $T$. Hence the order $K$ of Theorem~\ref{thm:pac} has the least Hausdorff rank of a nonempty linear order that is not isomorphic to $L(T)$ for any PAC tree $T$.
\end{corollary}
\begin{proof}
By \cite[Proposition~5]{AlvirRossegger}, a nonempty order $R$ of rank at most $1$ has finitely many blocks, and by Lemma~\ref{lem:adj-blocks}(1) each block is finite or of type $\omega$, $\omega^*$ or $\zeta$. Let $Q$ be obtained from $R$ by adding one point to each finite block, keeping the infinite blocks, and adding a new least point if $R$ has no least point and a new greatest point if $R$ has no greatest point. The endpoint properties of the blocks are unchanged, so no new adjacency joins two blocks of $R$, and only the added endpoints, when they are needed, form singleton blocks; the points added to finite blocks enlarge those blocks and belong to them. Thus $Q$ is a scattered order with endpoints whose blocks with at least two points are the enlarged blocks of $R$, in order, and $\Adj(Q)\cong R$ by Lemma~\ref{lem:adj-blocks}(3). Give $Q$ the standard computable presentation of a finite sum of finite chains and copies of $\omega$, $\omega^*$ and $\zeta$. Every cut of $Q$ is computable from finitely many data: the blocks contained in it and, if it divides a block, the last point of it in that block. So the tree of cuts $T_Q$ of Lemma~\ref{lem:treeofcuts} is a PAC tree with $L(T_Q)\cong\Adj(Q)\cong R$. The order $K$ has rank $2$ and is not of this form.
\end{proof}

\section*{Acknowledgments}
The author acknowledges the use of OpenAI's ChatGPT (GPT-6.3 Astra) in the preparation of this manuscript. Specifically, the model generated the initial proofs of the main results and assisted in drafting the exposition. The author also acknowledges the use of Anthropic's Claude (Claude Opus 5.5), which rewrote the manuscript over several revisions. The author independently verified every step of the mathematical arguments for correctness, rewrote and refined portions of the text and proofs, and takes full responsibility for the accuracy and integrity of the final paper.

\end{document}